\documentclass[a4paper,11pt]{article}
\usepackage[a4paper,left=23mm,right=23mm,top=22mm,bottom=23mm,footskip=11mm]{geometry}
\usepackage[T1]{fontenc}
\usepackage{lmodern,amsmath,amssymb,amsthm,mathtools,array,booktabs,graphicx}
\usepackage{xcolor}
\usepackage[unicode,hidelinks,bookmarksopen=false]{hyperref}
\usepackage{orcidlink}
\usepackage{microtype}
\newtheorem{theorem}{Theorem}
\newtheorem{lemma}[theorem]{Lemma}
\newtheorem{proposition}[theorem]{Proposition}

\definecolor{vermilion}{HTML}{E73121}
\definecolor{limestone}{HTML}{DDDAD0}
\definecolor{firedclay}{HTML}{AE644C}
\newcommand{\Face}[2]{{\raggedright\fontsize{23}{27}\selectfont #1\par}\smallskip
{\large Philipp Bogdan\,\orcidlink{0009-0009-7405-3555}\par}
{\itshape Imperial College London}\quad
\href{mailto:philipp.bogdan25@imperial.ac.uk}{\texttt{philipp.bogdan25@imperial.ac.uk}}\par
{\small #2\par}\smallskip}

\newcommand{\Milton}[1]{\par\smallskip\begingroup\leftskip=1em\rightskip=.6em\itshape
\hypertarget{milton-problem-#1}{}\textup{\textbf{Problem #1.}}\enspace\csname question#1\endcsname\par\endgroup\smallskip}
\expandafter\def\csname question1\endcsname{Is rank convexity equal to quasiconvexity for the two well problem in two spatial dimensions?}
\expandafter\def\csname question2\endcsname{For two-phase composites in two spatial dimensions, such that phase 1 occupies a volume fraction $f$, is the $G_f$-closure equal to its lamination closure when the fields on the right of the constitutive law have $n$ components, each being the sum of a real 2 component vector and the gradient of a scalar periodic potential, while the fields on the left of the constitutive law also have $n$ components, each having zero divergence, in which $n$ is an arbitrary positive integer?}
\expandafter\def\csname question3\endcsname{For three-dimensional isotropic composites each having an effective conductivity $\sigma_* I$ and being built from two isotropic materials having conductivities $\sigma I$ and $I$, can one characterize all possible conductivity functions $\sigma_*(\sigma)$?}
\expandafter\def\csname question4\endcsname{For three-dimensional isotropic composites of two isotropic phases, are all possible conductivity functions $\sigma_*(\sigma)$ achievable by multiple rank laminate microstructures and, if so, does it suffice to consider laminate microstructures where one laminates only in mutually orthogonal directions?}
\expandafter\def\csname question5\endcsname{For two-dimensional anisotropic composites of two anisotropic phases, are all possible conductivity functions $\boldsymbol\sigma_*(\boldsymbol\sigma_1,\boldsymbol\sigma_2)$ achievable by multiple rank laminate microstructures?}
\expandafter\def\csname question6\endcsname{Are there other geometries with isotropic effective permittivities that lie on the arc?}
\expandafter\def\csname question7\endcsname{Can any of these discovered geometries, having maximum absorption, can be replaced by simpler ones?}
\expandafter\def\csname question8\endcsname{Can one complete the characterization of the $G$-closure for a void (or rigid) phase mixed with an isotropic elastic phase?}
\expandafter\def\csname question9\endcsname{The bounds (4.1) imply $\mu_* -c\kappa_*\le\mu$ for all $c>0$. Can this inequality be improved, in 2 and/or 3 dimensions, for a range of $c>0$? Alternatively, can one construct composites of an elastic phase with void with $(\kappa_*,\mu_*)$ arbitrarily close to $(0,\mu)$?}
\expandafter\def\csname question10\endcsname{Identify, for given $c>0$, in 2 and/or 3 dimensions, isotropic microstructures of an elastic phase with void that have the largest possible value of $\mu_*-c\kappa_*$ (or a sequence of isotropic microstructures with moduli such that $\mu_*-c\kappa_*$ converges to its largest possible value).}
\expandafter\def\csname question11\endcsname{Is $4\mu/5$ the largest possible value of $\mu_*$ for a two-dimensional elastic material with voids, given that $\kappa_*=1/\kappa=0$?}
\expandafter\def\csname question12\endcsname{Can one obtain bounds that correlate the possible compressive and shear deformations of composites when these deformations are not infinitesimal?}
\expandafter\def\csname question13\endcsname{What are the possible $(\kappa_*,\mu_*)$-pairs for three-dimensional isotropic elastic polycrystals (composites built from a single crystal in various orientations)? The bounds of Hill [47] are optimal for $\kappa_*$ [7], but improved bounds for $\mu_*$ or $(\kappa_*,\mu_*)$ pairs are lacking. Hashin and Shtrikman obtained improved bounds on $\mu_*$ [46], but only under additional assumptions about crystal orientations, that are not generally valid.}
\expandafter\def\csname question14\endcsname{Can one obtain improved bounds on the elastic moduli pairs of isotropic composites of two isotropic elastic phases, and ultimately find the optimal ones?}

\usepackage{newunicodechar}
\usepackage{upquote}
\usepackage[font=small,labelfont=bf,labelsep=period]{caption}
\hypersetup{pdfauthor={Philipp Bogdan},pdftitle={A periodic composite whose conductivity function no laminate approaches},pdfdisplaydoctitle=true}
\numberwithin{equation}{section}
\DeclareMathOperator{\tr}{tr}
\DeclareMathOperator{\cof}{cof}
\DeclareMathOperator{\skw}{skew}
\DeclareMathOperator{\diag}{diag}
\DeclareMathOperator{\dv}{div}
\DeclareMathOperator{\spn}{span}
\renewcommand{\Re}{\operatorname{Re}}
\newcommand{\R}{\mathbb R}
\newcommand{\C}{\mathbb C}
\newcommand{\Z}{\mathbb Z}
\newcommand{\Tt}{\mathbb T^3}
\newcommand{\av}[1]{\langle #1\rangle}
\newcommand{\avx}[1]{\langle #1\rangle_{\chi}}
\newcommand{\avv}[2]{\langle #1\rangle_{#2}}
\newcommand{\avs}[1]{\langle\!\langle #1\rangle\!\rangle}
\newcommand{\Bs}{\mathcal B}
\newcommand{\Gs}{\mathcal G}
\newcommand{\Ks}{\mathcal K}
\newcommand{\Ls}{\mathcal L}
\newcommand{\Hs}{\mathcal H}

\newcommand{\PP}{\mathbb P}
\newcommand{\one}{\mathbf 1}
\newcommand{\eps}{\varepsilon}
\newcommand{\step}[1]{\par\smallskip\noindent\textit{#1}\enspace}
\newunicodechar{ℕ}{\ensuremath{\mathbb N}}
\newunicodechar{ℝ}{\ensuremath{\mathbb R}}
\newunicodechar{ℂ}{\ensuremath{\mathbb C}}
\newunicodechar{ℤ}{\ensuremath{\mathbb Z}}
\newunicodechar{→}{\ensuremath{\to}}
\newunicodechar{θ}{\ensuremath{\theta}}
\newunicodechar{∑}{\ensuremath{\Sigma}}
\newunicodechar{∧}{\ensuremath{\land}}
\newunicodechar{∃}{\ensuremath{\exists}}
\newunicodechar{∀}{\ensuremath{\forall}}
\newunicodechar{∈}{\ensuremath{\in}}
\newunicodechar{∉}{\ensuremath{\notin}}
\newunicodechar{∫}{\ensuremath{\smallint}}
\newunicodechar{•}{\ensuremath{\bullet}}
\newunicodechar{ᗮ}{\ensuremath{^{\perp}}}
\newunicodechar{ᵐ}{\ensuremath{^{\mathrm m}}}
\begin{document}
\Face{A periodic composite whose conductivity function no laminate approaches}{December 2026}
\textbf{Abstract.}
Milton asked whether every conductivity function $\sigma_*(\sigma)$ of a three-dimensional isotropic
composite of two isotropic phases is achieved by multiple-rank laminates, and if so whether laminates
in mutually orthogonal directions suffice. They do not. There is a periodic cell with cubic
symmetry, isotropic at every contrast, and there are three contrasts such that every laminate of the
two phases, of any rank, any layering directions and any volume fractions, isotropic or not, misses
the conductivity of the cell at one or more of the three by a fixed positive amount, measured in one
third of the trace. In the cell the phase of conductivity $1$
has a small volume fraction $b$. Against laminates with the same volume fractions the two contrasts
$1+1/b$ and $1+2/b$ are enough. The reason is that the three electric fields in a layer of a
laminate never become linearly dependent, at any contrast off the negative axis. As $b\to0$ the two
conductivities measure a signed area of the field. In a laminate the negative part of this area
vanishes in the limit, unless the two conductivities separate the laminate from the cell outright,
and the cell keeps a negative area.

\begin{figure}[h!]
\centering
\includegraphics[width=\textwidth]{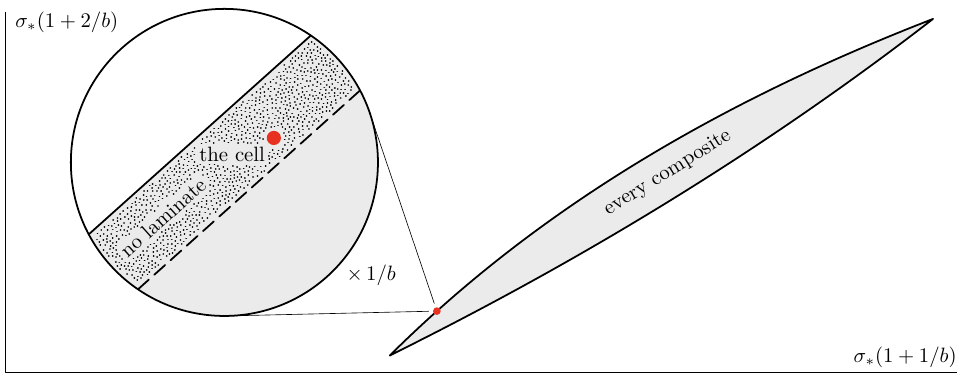}
\caption{The conductivities at the two contrasts of the composites in which the phase of conductivity
$1$ has volume fraction $b$. All of them lie in the lens. The glass magnifies a point of its upper
edge by the order of $1/b$: for small $b$ none of the laminates among them lies in the stippled
margin, and the cell does. The position of the cell in the margin is not to scale.}\label{fig:lens}
\end{figure}

\section{The question and the answer}\label{sec:intro}
\Milton{4}
The numbering and the wording are those of the arXiv version of Milton's list \cite{milton}. Where each
of its fourteen problems stands is set out in \cite{b26}.
In two dimensions every conductivity function of a composite of two isotropic phases is approximated
arbitrarily well by that of a laminate \cite{milton86}, \cite[Section~18.5]{book}.

Throughout, the two phases have conductivities $\sigma$ and $1$. The conductivity function of a
composite is its effective tensor $K(\sigma)$ as a function of $\sigma$, the region occupied by each
phase being the same at every $\sigma$. A \emph{laminate} is a multiple-rank laminate
of the two phases in the limit of separated scales, of any finite rank, with any layering directions
and any proportions (Section~\ref{sec:fields}). Its tensor $K_\Ls(\sigma)$ need not be isotropic.
We compare through $\sigma_\Ls(\sigma)=\tr K_\Ls(\sigma)/3$, which is the conductivity when the
laminate is isotropic. A \emph{cell} is a measurable set $S\subset\Tt=\R^3/\Z^3$, repeated
periodically. It is \emph{cubic} if it is invariant under the $48$ signed permutations of the
coordinates, and then $K_S(\sigma)=\sigma_*(\sigma)I$ for every $\sigma>0$.

\begin{theorem}\label{thm:main}
There are a cubic cell $S\subset\Tt$ with $0<|S|<1$, three contrasts
$\sigma_0,\sigma_1,\sigma_2>1$ and $\eps>0$ such that, $\sigma_*$ being the conductivity function
of $S$, every laminate $\Ls$ of the phases $\sigma$ and $1$ has
\[
   \max_{i=0,1,2}\ \bigl|\sigma_\Ls(\sigma_i)-\sigma_*(\sigma_i)\bigr|\ \ge\ \eps .
\]
\end{theorem}

So $\sigma_*$ is not a pointwise limit on $(0,\infty)$ of conductivity functions of laminates. The
laminates of Theorem~\ref{thm:main} include the isotropic ones of the question, and those that use
only mutually orthogonal directions, so both parts of the question are answered in the negative. One
may take $\sigma_1=1+1/b$ and $\sigma_2=1+2/b$ with $b=1-|S|$, and $\sigma_0$ close to $1$.
Section~\ref{sec:free} gives $\sigma_0$ and $\eps$ in terms of $b$ and of the gap $\eta$ of
Theorem~\ref{thm:cell} below.
One contrast cannot suffice: at a single contrast $\sigma>0$ every composite of the two phases has the effective
tensor of some laminate of the same volume fraction, by the bounds of Murat and Tartar and of Lurie
and Cherkaev and their attainment \cite{mt,lc,tartar}, \cite[Section~23.2]{book}.

\smallskip
\textbf{The test.} Take a composite, laminate or cell, in which the phase $\sigma$ has volume
fraction $f=1-b$. From its conductivities at the two contrasts $1+1/b$ and $1+2/b$ form
\begin{equation}\label{eq:score}
  M_c=\frac{b\,\bigl(\sigma_*(1+c/b)-1\bigr)}{c\,(1-b)}\quad(c=1,2),\qquad
  \Bs_t=\frac{1-6(1+t)^2(1-M_1)+\tfrac32(1+2t)^2(1-M_2)}{b},
\end{equation}
where $t$ is a parameter and $\sigma_*$ stands for $\sigma_\Ls$ in the case of a laminate. Thus
$\Bs_t$ is an affine function of the two conductivities. Its coefficients are those of a partial
fraction (Lemma~\ref{lem:score}). Every composite has $\Bs_t\ge0$, and $\Bs_t=0$ is a line tangent
to the region that the integral representation of $\sigma_*$ allows for the pair
(Section~\ref{sec:test}, Figure~\ref{fig:lens}). Put
\[
   L(t)=(3t-1)(1-2t),
\]
which is positive for $\tfrac13<t<\tfrac12$.

\begin{theorem}[Laminates]\label{thm:laminates}
Let $\tfrac13<t<\tfrac12$ and $\delta>0$. There is $b_0>0$ such that every laminate in which the phase
$\sigma$ has volume fraction $1-b$, with $0<b<b_0$, satisfies $\Bs_t\ge L(t)-\delta$.
\end{theorem}

\begin{theorem}[A cell]\label{thm:cell}
There are $t\in(\tfrac13,\tfrac12)$ and $\eta>0$, and cubic cells $S$ with $b=1-|S|$ arbitrarily small,
such that $\Bs_t\le L(t)-\eta$.
\end{theorem}

Theorems~\ref{thm:laminates} and~\ref{thm:cell} separate one cell from all laminates of its own
volume fraction by an affine inequality in two conductivities. The constant $L(t)$ cannot be
improved in Theorem~\ref{thm:laminates}: for every $t$ there are laminates with
$\Bs_t\to L(t)$ as $b\to0$ (Section~\ref{sec:select}). The cell of Theorem~\ref{thm:cell} is not
explicit. Its geometry comes from a solution of a nonlinear equation given by the theorem of Cauchy
and Kowalevski, and we have no numerical value for $\eta$. A third contrast near $1$ determines the
volume fraction up to a small error, and Section~\ref{sec:free} uses it, with one correcting layer, to
free the fractions and prove Theorem~\ref{thm:main}.

\begin{figure}[h!]
\centering
\includegraphics{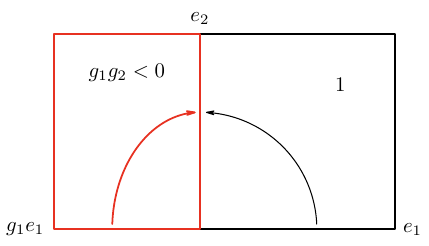}
\caption{The matrix $\diag(g_1,g_2,0)$ with $g_1<0<g_2$ turns the unit square of the applied fields
$e_1,e_2$ over, to signed area $g_1g_2<0$. Drawn for $g_1=-\frac34$, $g_2=1$.}\label{fig:square}
\end{figure}

\smallskip
\textbf{Why laminates fail.} Apply the three unit fields and collect the local fields as the columns
of a matrix $E$. Across an interface of a laminate the tangential field is continuous, so the passage
from a layer to a sublayer multiplies $E$ by $I+n\,l^T$, with $n$ the normal. The determinant of
this factor is a ratio of normal conductivities. Hence $\det E\ne0$ in every layer, for every $\sigma$
off the negative axis (Lemma~\ref{lem:orient}). For $\sigma>0$ this is the positivity of the
determinant in laminates, due to Briane and Nesi \cite{bn}. Now let the phase $1$ be dilute, of
fraction $b$, at contrast $1+\xi/b$, in a laminate with $\Bs_t\le1$. A laminate
with $\Bs_t>1$ needs no argument, since $L(t)<1$. In the conducting phase $(1+\xi t)E$ is then close in mean square to $I+\xi Y$ for
the single real matrix field $Y=(1+t)E_{1/b}-I$, where $E_{1/b}$ is the field matrix at $\xi=1$.
Write $e_2(Y)=\tr\cof Y$, the sum of the principal $2\times2$ minors, a sum of three signed areas.
A real matrix with $e_2(Y)<0$ has an eigenvalue with negative real part, and then $I+\xi Y$ is
singular at some $\xi$ in the right half-plane. Only the exact field is known to be nonsingular.
For fields of moderate size, a zero of the comparison determinant forces an error
in the approximation on a surrounding circle, by the argument principle. The difficulty is that
a laminate may carry very large fields on very rare layers, where the comparison of $(1+\xi t)E$
with $I+\xi Y$ is lost. Section~\ref{sec:large} shows, uniformly in the rank, the directions and
the proportions, that signed area cannot concentrate there. The identity
$|Y|^2+2e_2(Y)=(\tr Y)^2+2|\skw Y|^2$ and the vanishing mean of the minors of a gradient then turn
the area estimate into $\liminf_{b\to0}\Bs_t\ge L(t)$. In a periodic cell the fields are not tied to interfaces
in this way. The cell of Theorem~\ref{thm:cell} approximates a field of laminates of bounded rank, modulated
periodically and homogenised once more. At contrast $1+c/b$ its macroscopic field is, to leading
order, $(I+ct\,G)/(1+ct)$ with $G=I+D^2\psi$ for a periodic potential $\psi$, and $G$ has a negative
eigenvalue on part of the cell. There, in the conducting phase of some of the laminates, the matrix that plays the part of $Y$ is
$t\,\diag(g_1,g_2,0)$ with $g_1<0<g_2$. It turns the square of two applied
fields over (Figure~\ref{fig:square}), and the two conductivities of the cell give $\Bs_t=L(t)$ plus
twice a negative mean area, up to $O(b)$ (Section~\ref{sec:cell}).

\smallskip
\textbf{Where three dimensions enter.} They are used in the construction of the potential $\psi$
and, as far as we see, nowhere else. In Lemma~\ref{lem:potential} the entry of $\cof D^2\psi$ in the
direction of the negative eigenvalue is the product of the other two eigenvalues, and the set where
$G$ has a negative eigenvalue is a neighbourhood of a strict maximum of that product. In the plane
the corresponding entry is a single eigenvalue. No cell can be separated from the laminates there, since in the
plane laminates approach the conductivity function of every composite of two isotropic phases \cite{milton86}. This agrees with the work of
Alessandrini and Nesi \cite{an}, by which in the plane the field matrix of a periodic conductor at
real contrast has positive determinant almost everywhere.

\smallskip
\textbf{Earlier work.} Milton thought it quite likely that in three dimensions there are two-phase
geometries for which the $G$-closure and its lamination closure differ, and proposed conductivity in
a small magnetic field as a candidate \cite[Remark~2.4 of the arXiv version]{milton}. He pointed to the positive determinant in laminates
\cite{bn}, to periodic cells of interlinked rings in which the determinant changes sign \cite{bmn},
and to the sign of $\tr\cof E$, to which the sign of the effective Hall coefficient is related \cite{bergman83,bm09}, as a
quantity that might separate the two classes. Briane and Nesi studied this quantity, the second
invariant of the field matrix, in laminates: it is non-negative in orthogonal laminates of isotropic
phases, and it takes negative values in a laminate of three phases \cite[Theorem~2.15 and
Section~6.3, Proposition~2.14]{bn}. They also used the positive determinant to show that laminates of three or
more phases do not attain the Hashin and Shtrikman bounds in certain regimes \cite{bn}. Kern has since found two-phase laminates, numerically, in which the
Hall coefficient is reversed \cite{kern}, so that sign alone does not separate them. What does is
the determinant itself, used at complex contrast and in the dilute limit. Laminates are known not to
reach the whole $G$-closure for an elastic composite of seven phases built on an example of
\v{S}ver\'ak \cite[Section~31.9]{book}, and, by a recent preprint, for planar two-phase composites
governed by systems whose potentials have $16$ or more components \cite{cao}, there too by way of a
medium that is locally a laminate. The representation of
$\sigma_*(\sigma)$ by a positive measure, on which the test rests, goes back to Bergman, Milton,
and Golden and Papanicolaou \cite{bergman,milton81,gp}.

Section~\ref{sec:fields} fixes the fields and proves the orientation lemma. Section~\ref{sec:test}
explains the test. Section~\ref{sec:lam} proves Theorem~\ref{thm:laminates}, Section~\ref{sec:cell}
proves Theorem~\ref{thm:cell} and Section~\ref{sec:free} proves Theorem~\ref{thm:main}.
Section~\ref{sec:lean} states what has been checked formally. We write $|A|$ for the
Frobenius norm of a matrix, $A:B=\tr(A^TB)$, and $x^-=\max(-x,0)$.

\section{Fields in a laminate and in a cell}\label{sec:fields}
Let $\Omega$ be a probability space with mean $\av{\cdot}$, and let $\Gs$ be a closed subspace of
$L^2(\Omega;\R^3)$ whose elements have mean zero. We call them \emph{gradients}. Let $\Gamma$ be the
orthogonal projection onto $\Gs$, extended to complex fields, and to matrix fields column by column.
A field $j$ with $\Gamma j=0$ is \emph{solenoidal}. Constants are solenoidal. For complex fields all
inner products and squared norms are Hermitian. Two cases occur.

\emph{The cell.} $\Omega=\Tt$ with Lebesgue measure and $\Gs=\{\nabla u:\ u\in H^1(\Tt)\}$.

\emph{The laminate.} A laminate $\Ls$ is a finite binary tree. Each leaf carries one of the two
phases. Each fork $v$ carries a unit normal $n_v\in\R^3$ and proportions $\theta_v$ and
$1-\theta_v$ in $(0,1)$ for its two children. $\Omega$ is the set of leaves, the weight of a leaf
being the product of the proportions along its path from the root. Its \emph{rank} is the depth of
the tree. For a fork $v$ let $\varphi_v$ be the function on $\Omega$ that is constant on the leaves
below each child of $v$, vanishes on the leaves not below $v$, is positive below the first child, and has $\av{\varphi_v}=0$ and
$\av{\varphi_v^2}=1$. Together with the constant $1$ the $\varphi_v$ form an orthonormal basis of
the functions on $\Omega$. We set
\[
    \Gs=\spn\{\varphi_v\,n_v:\ v\ \text{a fork}\}.
\]
So a matrix field has its columns in $\Gs$ exactly when its mean is zero and, at every fork $v$, its
means over the two children differ by $n_v\,l^T$ for some vector $l$. This is the continuity of the
tangential field across the layers.

In both cases, for every real function $u\in L^2(\Omega)$,
\begin{equation}\label{eq:trace}
   \Gamma(uI)\ \text{is symmetric and}\quad \tr\Gamma(uI)=u-\av{u}.
\end{equation}
In the cell $\Gamma$ is the Fourier multiplier $k\otimes k/|k|^2$. In the laminate
$\Gamma(uI)=\sum_v\av{\varphi_vu}\,\varphi_v\,n_v\otimes n_v$ and $\sum_v\av{\varphi_vu}\varphi_v=u-\av u$.

Let $\chi$ be the indicator of the phase $\sigma$, let $f=\av\chi$ and write $\sigma=1+h$.
The next lemma is standard. For random media, existence and uniqueness of the fields and analyticity
of the effective tensor off the negative axis are in \cite[Sections~3 and~4]{gp}, and a Hilbert space
split into orthogonal subspaces, finite-dimensional ones included, is the setting of
\cite[Section~12.7]{book}. We include the short proof.

\begin{lemma}[The field matrix]\label{lem:field}
Let $\sigma=1+h\in\C\setminus(-\infty,0]$. There is a unique matrix field $E_h$ with the columns of
$E_h-I$ in $\Gs$ and with solenoidal current $(1+h\chi)E_h$. It satisfies
\begin{equation}\label{eq:proj}
   E_h=I-h\,\Gamma(\chi E_h)=I-h(1+h\,\Gamma\chi\Gamma)^{-1}W,\qquad W=\Gamma(\chi I).
\end{equation}
The effective tensor $K(\sigma)=\av{(1+h\chi)E_h}=I+h\av{\chi E_h}$ is symmetric and analytic in
$\sigma$, and for every $v\in\C^3$
\begin{equation}\label{eq:energy}
   \bar v^TK(\sigma)v=\av{(1-\chi)|E_hv|^2}+\sigma\av{\chi|E_hv|^2}.
\end{equation}
For a constant matrix $F$, the field $E_hF$ is the only matrix field $E$ with the columns of $E-F$
in $\Gs$ and with solenoidal current $(1+h\chi)E$.
For $\sigma>0$ and real $v$ we have $v\cdot K(\sigma)v=\min\{\av{(1+h\chi)|e|^2}:\ e-v\in\Gs\}$.
\end{lemma}
\begin{proof}
Write $E_h=I+g$ with the columns of $g$ in $\Gs$. The current is solenoidal exactly when
$g+h\Gamma(\chi g)+h\Gamma(\chi I)=0$, that is $(1+h\,\Gamma\chi\Gamma)g=-hW$ on $\Gs$. The operator
$\Gamma\chi\Gamma$ is self-adjoint on $\Gs$ and lies between $0$ and $1$, so $1+h\,\Gamma\chi\Gamma$ is the identity for $h=0$ and otherwise invertible unless $-1/h\in[0,1]$, which
is excluded. This gives existence, uniqueness, \eqref{eq:proj} and analyticity, and the same with $I$ replaced
by $F$. Let $e=E_hv$ and
$j=(1+h\chi)e$. Since $e-v$ is a gradient and $j$ is solenoidal, $\av{\bar e^Tj}=\bar v^T\av j
=\bar v^TK(\sigma)v$, which is \eqref{eq:energy}. The same computation without conjugation
gives $u^TK(\sigma)v=\av{(1+h\chi)(E_hu)^T(E_hv)}$, so $K$ is symmetric. For $\sigma>0$ the
equations are the Euler equations of the stated convex minimum problem.
\end{proof}

In the cell this is the usual cell problem. In the laminate it is the multiple-rank laminate in the
limit of separated scales \cite[Chapter~9]{book}: the next lemma shows that the tensor obeys the
lamination formula at every fork.

\begin{lemma}[A fork]\label{lem:fork}
Let the root of a laminate have normal $n$ and proportions $\theta$, $1-\theta$, and let its two
subtrees $\Ls_1,\Ls_2$ have tensors $K_1,K_2$ and field matrices $E^{(1)}_h,E^{(2)}_h$. Let
$\sigma\in\C\setminus(-\infty,0]$. There is $z\in\C^3$ such that, with
$F_1=I+(1-\theta)\,n\,z^T$ and $F_2=I-\theta\,n\,z^T$,
\begin{enumerate}\itemsep0pt
\item[\textup{(i)}] $E_h=E^{(i)}_hF_i$ on the leaves of $\Ls_i$,
\item[\textup{(ii)}] $K=\theta K_1F_1+(1-\theta)K_2F_2$ and $n^TK_1F_1=n^TK_2F_2=n^TK$,
\item[\textup{(iii)}] $n\cdot K_in\ne0$ and $\det F_i=(n\cdot Kn)/(n\cdot K_in)$.
\end{enumerate}
\end{lemma}
\begin{proof}
Let $\Omega_i$ be the set of leaves of $\Ls_i$ and $\varphi$ the function of the root. Then
$\Gs=\Gs_1\oplus\Gs_2\oplus\spn\{\varphi n\}$, orthogonally, where $\Gs_i$ consists of the gradients
of $\Ls_i$ extended by zero. The component of $E_h-I$ along $\varphi n$ is $\varphi\,n\,c^T$ for
some $c\in\C^3$, so the means of $E_h$ over $\Omega_1$ and $\Omega_2$ are $F_1$ and $F_2$ with
$z=c/\sqrt{\theta(1-\theta)}$. On $\Omega_i$ the columns of $E_h-F_i$ lie in $\Gs_i$ and the
current is orthogonal to $\Gs_i$. The field $E^{(i)}_hF_i$ has the same two properties, and (i)
follows from the uniqueness in Lemma~\ref{lem:field} applied to $\Ls_i$. So the mean current over
$\Omega_i$ is $K_iF_i$, which gives the first identity of (ii). Orthogonality of the current to
$\varphi\,n\,u^T$ for every vector $u$ gives $n^TK_1F_1=n^TK_2F_2$, and both equal their weighted mean $n^TK$.
By \eqref{eq:energy} for $\Ls_i$, $n\cdot K_in=\mu_0+\sigma\mu_1$ with $\mu_0,\mu_1\ge0$ and
$\mu_0+\mu_1=\av{|E^{(i)}_hn|^2}\ge|n|^2=1$, which is not zero because $\sigma\notin(-\infty,0]$.
Finally $F_in=(\det F_i)\,n$ since $F_i-I$ is a multiple of $n\,z^T$. Applying
$n^TK_iF_i=n^TK$ to $n$ gives (iii).
\end{proof}

Eliminating $z$ from (ii) gives the lamination formula
$K=\theta K_1+(1-\theta)K_2-\theta(1-\theta)\,(K_1-K_2)n\otimes n(K_1-K_2)/\,n\cdot((1-\theta)K_1+\theta K_2)n$.
The denominator is again of the form $\mu_0+\sigma\mu_1$ with $\mu_0,\mu_1\ge0$ and $\mu_0+\mu_1\ge1$,
so it is not zero.

\begin{lemma}[Orientation]\label{lem:orient}
In a laminate $\det E_h\ne0$ on every leaf, for every $\sigma=1+h\in\C\setminus(-\infty,0]$.
For $\sigma>0$ the determinant is positive.
\end{lemma}
\begin{proof}
For a single leaf $E_h=I$. By Lemma~\ref{lem:fork}(i) the field matrix on a leaf is the product of the
matrices $F_i$ met along its path, in order. Each has non-zero determinant by (iii), since
$n\cdot Kn\ne0$ for the laminate itself by the argument given there for $K_i$. For $\sigma>0$ all
the numbers $n\cdot Kn$ are positive.
\end{proof}

For $\sigma>0$ this is the theorem of Briane and Nesi \cite[Theorem~2.13]{bn}, and the proof follows
theirs \cite[Section~6.1]{bn}, where the field on one layer is that on another times the identity plus
a rank-one matrix, of determinant a ratio of normal conductivities. We shall need it off the real axis.

\smallskip
\textbf{The representation.} Suppose $0<f<1$ and write $\avx{\cdot}=\av{\chi\,\cdot}/f$ for the mean
over the phase $\sigma$. On the matrix fields supported in that phase, with the inner product
$\avx{A:B}$, the operator $T=\chi\Gamma\chi$ is self-adjoint and $0\le T\le1$. Multiplying
\eqref{eq:proj} by $\chi$ gives
\begin{equation}\label{eq:core}
     \chi E_h=(1+hT)^{-1}\chi I .
\end{equation}
Let $\mu$ be the spectral measure of $T$ at the unit vector $\chi I/\sqrt3$, so that
$\avx{I:\phi(T)\chi I}=3\int\phi\,d\mu$ for continuous $\phi$. It is a probability measure on $[0,1]$.

\begin{lemma}[Bergman, Milton, Golden and Papanicolaou]\label{lem:rep}
For a laminate or a cell with $0<f<1$, and $\sigma_*(\sigma)=\tr K(\sigma)/3$,
\begin{equation}\label{eq:rep}
   M(h):=\frac{\sigma_*(1+h)-1}{f\,h}=\int_0^1\frac{d\mu(x)}{1+hx},\qquad \int_0^1x\,d\mu(x)=\frac{1-f}{3}.
\end{equation}
At $h=0$ the quotient is defined by continuity. For $h>0$,
\begin{equation}\label{eq:secant}
   \frac{f}{1+h}\le\frac{\sigma_*(1+h)-1}{h}\le f,\qquad 0\le\frac{d\sigma_*}{d\sigma}(1+h)\le f .
\end{equation}
\end{lemma}
\begin{proof}
By \eqref{eq:core}, $\tr K=3+h\av{\chi I:E_h}=3+3hf\int(1+hx)^{-1}d\mu$. By \eqref{eq:trace},
$3f\int x\,d\mu=\av{\chi I:\Gamma(\chi I)}=\av{\chi\tr W}=f-f^2$. The inequalities follow from
$1/(1+h)\le1/(1+hx)\le1$ and from $\frac{d}{dh}\bigl(hM(h)\bigr)=\int(1+hx)^{-2}d\mu$.
\end{proof}

\section{The test}\label{sec:test}
Fix a composite with $f=1-b$ and $0<b<1$. Let $\gamma$ be the image of $\mu$ under $x\mapsto x/b$,
the spectral measure of $T/b$. It is a probability measure on $[0,1/b]$ with $\int x\,d\gamma=\frac13$,
so $d\rho=3x\,d\gamma$ is a probability measure too. By \eqref{eq:rep} the numbers $M_c$ of
\eqref{eq:score} are $M_c=M(c/b)=\int(1+cx)^{-1}d\gamma$, and therefore
\begin{equation}\label{eq:onem}
   1-M_c=\frac c3\int\frac{d\rho(x)}{1+cx}.
\end{equation}

\begin{lemma}[The test as an integral]\label{lem:score}
With $r(x)=(x-t)/(1+x)$,
\[
  \Bs_t=\frac1b\int\frac{2(x-t)^2}{(1+x)(1+2x)}\,d\rho(x)
        =\frac1b\int r^2\Bigl(1+\frac1{1+2x}\Bigr)d\rho\ \ \ge\ \frac1b\int r^2\,d\rho\ \ge0 .
\]
\end{lemma}
\begin{proof}
By \eqref{eq:onem}, $6(1+t)^2(1-M_1)=2(1+t)^2\int(1+x)^{-1}d\rho$ and
$\frac32(1+2t)^2(1-M_2)=(1+2t)^2\int(1+2x)^{-1}d\rho$. The partial fractions
$1-2(1+t)^2/(1+x)+(1+2t)^2/(1+2x)=2(x-t)^2/((1+x)(1+2x))$ give the first formula, and
$2/(1+2x)=(1+x)^{-1}\bigl(1+1/(1+2x)\bigr)$ gives the second.
\end{proof}

\textbf{The plane of the two conductivities.} Figure~\ref{fig:lens} shows the plane of the
conductivities at $1+1/b$ and $1+2/b$, in which $(M_1,M_2)$ are affine coordinates. Jensen's inequality for
$\gamma$ gives $M_1\ge\frac34$ and, because $1/(1+2x)=u/(2-u)$ is a convex function of $u=1/(1+x)$,
also $M_2\ge M_1/(2-M_1)$. By Lemma~\ref{lem:score}, $\Bs_t\ge0$ for every real $t$, with equality
only if $\rho$ is the unit mass at $t$. The pair is then
$P_t=\bigl(1-\frac1{3(1+t)},\,1-\frac2{3(1+2t)}\bigr)$, and the line $\Bs_t=0$ is the tangent at $P_t$
to the curve $t\mapsto P_t$, $t\ge\frac13$. Of \eqref{eq:rep} these bounds use only that $\gamma$ is a probability measure on $[0,\infty)$ with mean $\frac13$,
and not that $\gamma$ lives on $[0,1/b]$. So at a fixed $b$ the lens between the two curves is an outer
bound: every composite of volume fraction $1-b$ lies in it. Bergman bounded the conductivity of an
isotropic composite of known volume fraction at one contrast given its value at another
\cite{bergman76,bergman}, \cite[Section~27.5]{book}, and the lens is a bound of this kind. The number $b\,\Bs_t$ is
$\frac32(1+2t)^2$ times the depth below the tangent at $P_t$, measured along the coordinate $M_2$.
Theorem~\ref{thm:laminates} says that for $\frac13<t<\frac12$ and small $b$ no laminate has
$\Bs_t<L(t)-\delta$. For some such $t$ and some $\delta>0$, Theorem~\ref{thm:cell} gives cells that do. At the ends
$t=\frac13$ and $t=\frac12$ the margin closes, since $L=0$ there.

\section{Laminates stay above \texorpdfstring{$L$}{L}}\label{sec:lam}
Throughout this section $\tfrac13<t<\tfrac12$ is fixed, $a=t-\tfrac13$ and
$L=L(t)=3ta-9a^2$. We consider a laminate with $f=1-b$, $0<b\le\tfrac12$, and write
$\Bs=\Bs_t$. Constants called $C$ depend on $t$ only. Put
\begin{equation}\label{eq:Ydef}
   E=E_{1/b},\qquad Y=(1+t)E-I,\qquad X=\tfrac13I-\tfrac1bW,\qquad D=-\tfrac1b\,\Gamma(\chi Y).
\end{equation}

\subsection{The field \texorpdfstring{$Y$}{Y}}
\begin{lemma}\label{lem:Y}
\begin{enumerate}\itemsep0pt
\item[\textup{(i)}] $Y=aI+X+D$. The columns of $D$ are gradients. In the phase $\sigma$ the matrix
$X$ is symmetric with $\tr X=0$.
\item[\textup{(ii)}] $\av{|D|^2}/f=\frac1b\int r^2d\rho\le\Bs$.
\item[\textup{(iii)}] $|\avx{\tr Y}-3a|\le\sqrt{b\Bs}$ and $|\avx{|Y|^2}-3ta|\le2\sqrt{b\Bs}$.
\item[\textup{(iv)}] For $\Re\xi>0$ let $A_\xi=(1+\xi t)E_{\xi/b}$. Then
$\avx{|A_\xi-I-\xi Y|^2}\le|\xi|^2|1-\xi|^2\,b\Bs/(4\Re\xi)$.
\end{enumerate}
\end{lemma}
\begin{proof}
(i) By \eqref{eq:proj} with $h=1/b$, $E=I-\Gamma(\chi E)/b$. Inserting $E=(I+Y)/(1+t)$ gives
$Y=tI-W/b-\Gamma(\chi Y)/b=aI+X+D$. By \eqref{eq:trace}, $W$ is symmetric and
$\tr W=\chi-f$, so $\tr X=1-(1-f)/b=0$ where $\chi=1$.

For the rest we use \eqref{eq:core}. With $x$ the spectral variable of $T/b$, the field
$\chi E_{\xi/b}$ is $(1+\xi x)^{-1}$ applied to $\chi I$. Hence $\chi Y$ is $-r(x)$ applied to
$\chi I$, and for every bounded function $\phi$
\[
   \avx{|\phi(T/b)\chi I|^2}=3\int|\phi|^2d\gamma,\qquad \avx{I:\phi(T/b)\chi I}=3\int\phi\,d\gamma .
\]
(ii) Since $\Gamma$ is a projection, $\av{|\Gamma(\chi Y)|^2}=f\avx{\chi Y:T\chi Y}=3fb\int x\,r^2d\gamma
=fb\int r^2d\rho$. Divide by $b^2$ and use Lemma~\ref{lem:score}.

(iii) By Cauchy and Schwarz and Lemma~\ref{lem:score}, $\int|r|\,d\rho\le\sqrt{b\Bs}$. The
identities
\[
   r(x)=-t+3x\cdot\frac{1+t}{3(1+x)},\qquad
   r(x)^2=t^2+3x\Bigl(-\frac t3+r(x)\,\frac{tx+1+2t}{3(1+x)}\Bigr),
\]
together with $\frac{1+t}{1+x}=1-r(x)$ and $0<\frac{tx+1+2t}{1+x}\le1+2t\le2$, give after
integration against $\gamma$
\[
   \int r\,d\gamma=-a-\frac13\int r\,d\rho,\qquad
   \Bigl|\int r^2d\gamma-ta\Bigr|\le\frac23\int|r|\,d\rho .
\]
Now $\avx{\tr Y}=-3\int r\,d\gamma$ and $\avx{|Y|^2}=3\int r^2d\gamma$.

(iv) In the phase $\sigma$ the matrix $A_\xi-I-\xi Y$ is the function
\[
   \frac{1+\xi t}{1+\xi x}-1+\xi\,\frac{x-t}{1+x}=-\,\xi(1-\xi)\,\frac{x\,r(x)}{1+\xi x}
\]
of $T/b$ applied to $\chi I$. Its mean square is
$|\xi(1-\xi)|^2\int x\,r^2\,|1+\xi x|^{-2}d\rho$, and $|1+\xi x|^2\ge(1+x\Re\xi)^2\ge4x\Re\xi$.
\end{proof}

\subsection{Signed area and the test}
For a real $3\times3$ matrix $A$ let $e_2(A)=\tr\cof A=\tfrac12\bigl((\tr A)^2-\tr(A^2)\bigr)$. Then
\begin{equation}\label{eq:e2}
  |A|^2+2e_2(A)=(\tr A)^2+2|\skw A|^2,\qquad |e_2(A)|\le|A|^2,\qquad e_2(n\,l^T)=0 ,
\end{equation}
where $\skw A=(A-A^T)/2$. The first identity follows from $\tr(A^2)=|A|^2-2|\skw A|^2$, and the
bound from the first identity and $(\tr A)^2\le3|A-\skw A|^2$.

For a node $v$ of the laminate, fork or leaf, let $\avv{\cdot}{v}$ be the mean over the leaves
below $v$ with their relative weights. For a field $F$ write $F_v=\avv Fv$, and let $p_v=\avv\chi v$.

\begin{lemma}[Means over the children of a fork]\label{lem:mart}
Let $v$ be a fork with children $v_1,v_2$, normal $n$ and proportions $\theta,1-\theta$.
\begin{enumerate}\itemsep0pt
\item[\textup{(a)}] If the columns of $F-\av F$ are gradients, then $F_{v_1}-F_{v_2}=n\,l^T$ for some vector $l$.
\item[\textup{(b)}] If the columns of $J$ are solenoidal, then $n^T(J_{v_1}-J_{v_2})=0$.
\item[\textup{(c)}] $W_{v_1}-W_{v_2}=(p_{v_1}-p_{v_2})\,n\otimes n$.
\end{enumerate}
Consequently, for such $F$ and $J$ and every node $v$,
\begin{equation}\label{eq:mart}
  \avv{e_2(F)}v=e_2(F_v),\qquad \avv{F^TJ}v=F_v^TJ_v,\qquad \avv{W^2-\chi W}v=W_v^2-p_vW_v .
\end{equation}
\end{lemma}
\begin{proof}
(a) $F-\av F=\sum_u\varphi_u\,n_u\,c_u^T$. If $u$ lies below $v_1$ or $v_2$ the mean of $\varphi_u$
over that child is zero, and every other $\varphi_u$ with $u\ne v$ is constant below $v$. Only
$u=v$ contributes to the difference. (b) $\av{\varphi_v\,n\cdot Ju}=0$ for every vector $u$, and
$\av{\varphi_vJ}$ is a positive multiple of $J_{v_1}-J_{v_2}$. (c) follows from
$W=\sum_u\av{\varphi_u\chi}\varphi_u\,n_u\otimes n_u$ and $\chi-f=\sum_u\av{\varphi_u\chi}\varphi_u$ as in (a).

For a bilinear map $\beta$ and $A_v=\theta A_{v_1}+(1-\theta)A_{v_2}$, $B_v$ likewise,
\begin{equation}\label{eq:bil}
 \theta\beta(A_{v_1},B_{v_1})+(1-\theta)\beta(A_{v_2},B_{v_2})-\beta(A_v,B_v)
   =\theta(1-\theta)\,\beta(A_{v_1}-A_{v_2},B_{v_1}-B_{v_2}).
\end{equation}
For the three expressions in \eqref{eq:mart} the right side is $\theta(1-\theta)$ times $e_2(n\,l^T)=0$,
$\,l\,n^T(J_{v_1}-J_{v_2})=0$, and $(p_{v_1}-p_{v_2})^2\bigl((n\otimes n)^2-n\otimes n\bigr)=0$. So each
expression at $v$ is the weighted mean of its values at the children. Induction from the leaves, where
$p_v=\chi$, gives \eqref{eq:mart}.
\end{proof}

In particular $\av{e_2(D)}=0$, because $D$ is a gradient with mean zero.

\begin{proposition}\label{prop:area}
$\ \Bs\ \ge\ L+2\avx{e_2(Y)}-3\sqrt{b\Bs}$.
\end{proposition}
\begin{proof}
In the phase $\sigma$, Lemma~\ref{lem:Y}(i) gives $\tr Y=3a+\tr D$ and $\skw Y=\skw D$. By
\eqref{eq:e2} for $Y$ and then for $D$,
\[
  \avx{|Y|^2+2e_2(Y)}=9a^2+6a\avx{\tr D}+\avx{(\tr D)^2+2|\skw D|^2}
     \le 9a^2+6a\avx{\tr D}+\frac1f\av{|D|^2+2e_2(D)} .
\]
The last mean is $\av{|D|^2}\le f\Bs$ by Lemma~\ref{lem:Y}(ii). Also $\avx{\tr D}=\avx{\tr Y}-3a$
and $6a<1$. Lemma~\ref{lem:Y}(iii) gives $3ta-2\sqrt{b\Bs}+2\avx{e_2(Y)}\le9a^2+\sqrt{b\Bs}+\Bs$.
\end{proof}

So Theorem~\ref{thm:laminates} follows once the mean of $e_2(Y)$ over the conducting phase is shown
to be almost non-negative when $\Bs\le1$. Without a bound on $\Bs$ it need not be: a simple laminate
has $e_2(Y)=t(2t-1)<0$ in the conducting phase, and $\Bs$ of order $1/b$. Fields of size up to a small multiple of $1/b$ are treated in
Section~\ref{sec:moderate} by the determinant. Larger fields occupy a part of the
conducting phase of order $b^2$ at most, by Chebyshev's inequality and Lemma~\ref{lem:Y}(iii), and
are treated in Section~\ref{sec:large}.

\subsection{Moderate fields}\label{sec:moderate}
\begin{lemma}[A zero that cannot be removed]\label{lem:zero}
Let $0<\Delta<1$ and let $\mathcal Z_\Delta$ be the set of real $3\times3$ matrices $Z$ with
$|Z|\le2$ and $e_2(Z)\le-\Delta$. There are finitely many closed disks $\mathbb D_1,\dots,\mathbb D_m$ in the open
right half-plane and a number $\delta_\Delta>0$ such that for every $Z\in\mathcal Z_\Delta$ there is
an $i$ with the following property. If a matrix function $A$ is analytic near $\mathbb D_i$ and
$|A(w)-I-wZ|<\delta_\Delta$ on the circle $\partial\mathbb D_i$, then $\det A$ vanishes somewhere in $\mathbb D_i$.
\end{lemma}
\begin{proof}
A real matrix whose eigenvalues all have non-negative real part has $e_2\ge0$. Indeed for real
eigenvalues $y_1,y_2,y_3\ge0$ this is clear, and for a real eigenvalue $y_0\ge0$ and a conjugate pair
$u,\bar u$ with $\Re u\ge0$ we have $e_2=|u|^2+2y_0\Re u$. So $Z\in\mathcal Z_\Delta$ has an
eigenvalue $y$ with $\Re y<0$, and $\det(I+wZ)$ vanishes at $w_0=-1/y$, which has
$\Re w_0>0$. This determinant is a polynomial in $w$ equal to $1$ at $w=0$. Choose a closed disk
$\mathbb D$ in the right half-plane, centred at $w_0$, with no zero of it on $\partial\mathbb D$, and let $s>0$ be
the least singular value of $I+wZ$ over $w\in\partial\mathbb D$. Suppose $|Z'-Z|\max_{\partial\mathbb D}|w|<s/4$
and $|A(w)-I-wZ'|<s/4$ on $\partial\mathbb D$. Then for $0\le\tau\le1$ the function
$A_\tau=I+wZ+\tau(A-I-wZ)$ differs from $I+wZ$ by less than $s/2$ on $\partial\mathbb D$ and is invertible
there. The number of zeros of $\det A_\tau$ in $\mathbb D$ is given by the argument principle, depends
continuously on $\tau$, and is at least one at $\tau=0$. So $\det A$ has a zero in $\mathbb D$. The set
$\mathcal Z_\Delta$ is compact. Cover it by finitely many of the neighbourhoods just found and let
$\delta_\Delta$ be the least of the numbers $s/4$.
\end{proof}

\begin{lemma}[Moderate fields]\label{lem:moderate}
Let $0<\Delta<1$. There is $C_\Delta$, depending on $\Delta$ and $t$ only, such that for every
laminate with $f=1-b$, $0<b\le\frac12$, and every $\kappa\ge b$,
\[
   \avx{e_2(Y)^-\,\one_{\{|Y|\le\kappa/b\}}}\ \le\ C_\Delta\,\kappa\,\Bs+\Delta\bigl(1+\avx{|Y|^2}\bigr).
\]
\end{lemma}
\begin{proof}
Take the disks $\mathbb D_i$ and $\delta_\Delta$ of Lemma~\ref{lem:zero}, and concentric closed disks
$\mathbb D_i'$ of radius larger by $d_i>0$, still in the open right half-plane. Fix $R\ge1$. On a leaf
of the phase $\sigma$ consider the analytic function $\Phi(w)=A_{w/R}-I-(w/R)Y$ of $w$, $\Re w>0$,
with $A_\xi$ as in Lemma~\ref{lem:Y}(iv). By Lemma~\ref{lem:orient}, $\det A_{w/R}\ne0$ for
$\Re w>0$. So if $Y/R\in\mathcal Z_\Delta$ on that leaf, Lemma~\ref{lem:zero} applied to
$A(w)=A_{w/R}=I+w(Y/R)+\Phi(w)$ gives $\sup|\Phi|\ge\delta_\Delta$ over the union of the $\mathbb D_i$. Since
$|\Phi|^2$ is subharmonic, its value at a point of $\mathbb D_i$ is at most its mean over the disk of radius
$d_i$ about that point, hence at most $(\pi d_i^2)^{-1}\int_{\mathbb D_i'}|\Phi|^2$. Averaging over
the phase and using Lemma~\ref{lem:Y}(iv) with $\xi=w/R$,
\[
  \avx{\sup\nolimits_{\cup\mathbb D_i}|\Phi|^2}\le\sum_i\frac{|\mathbb D_i'|}{\pi d_i^2}\ \sup_{w\in\mathbb D_i'}
     \frac{|w|^2(1+|w|)^2}{4\Re w}\cdot\frac{b\Bs}{R}=:C'_\Delta\frac{b\Bs}R .
\]
By Chebyshev's inequality the leaves of the phase $\sigma$ with $Y/R\in\mathcal Z_\Delta$ have
conditional weight at most $C'_\Delta b\Bs/(\delta_\Delta^2R)$.

Now let $R$ run over the numbers $2^k$, $k\ge0$, with $2^k\le\kappa/b$. A leaf with $|Y|\le\kappa/b$
has $|Y|<2R$ for one such $R$ with $R\le\max(1,|Y|)$. If $e_2(Y)\le-\Delta R^2$ then
$Y/R\in\mathcal Z_\Delta$. These leaves contribute at most
$4R^2\cdot C'_\Delta b\Bs/(\delta_\Delta^2R)$ to the mean, by \eqref{eq:e2}, and the sum over $R$ is
at most $8C'_\Delta\delta_\Delta^{-2}\kappa\Bs$. On the other leaves
$e_2(Y)^-<\Delta R^2\le\Delta(1+|Y|^2)$.
\end{proof}

\subsection{Stopping a laminate}\label{sec:stop}
The means $F_v$ of a field $F$ as in Lemma~\ref{lem:mart}(a) form a martingale on the tree with
increments of rank at most one, the picture of a laminate in \cite[Definition~4]{cassese}; compare
the bi-martingales of Aumann and Hart \cite{ah}. The construction below splits forks at the
points $v(\lambda)$ and stops the refined martingale, and \eqref{eq:stoplaw} is the optional stopping
identity.

\begin{figure}[h!]
\centering
\includegraphics{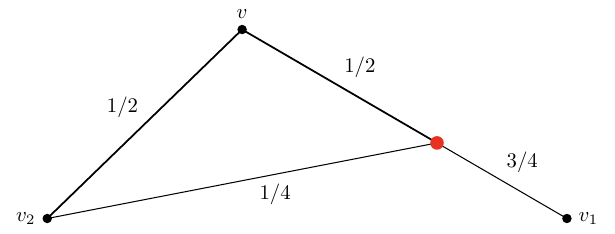}
\caption{A fork $v$ with proportions $\frac38$, $\frac58$ and a stop at $v(\frac34)$, in vermilion.
The new children of $v$ are the stop and $v_2$, with proportions $\frac12$ each. The fine lines show
the stop as the mixture of $v_1$ and $v_2$ in proportions $\frac34$, $\frac14$, so the weights of
$v_1$ and $v_2$ are still $\frac12\cdot\frac34=\frac38$ and $\frac12\cdot\frac14+\frac12=\frac58$.}\label{fig:cut}
\end{figure}

Let $v$ be a fork with children $v_1,v_2$ and proportions $\theta,1-\theta$. For $0\le\lambda\le1$ let
$v(\lambda)$ be the fork with the same children and the proportions $\lambda,1-\lambda$, so that
$\avv\cdot{v(\lambda)}=\lambda\avv\cdot{v_1}+(1-\lambda)\avv\cdot{v_2}$. Thus $v(\theta)=v$,
$v(1)=v_1$ and $v(0)=v_2$. We call the nodes and all the $v(\lambda)$ the \emph{points} of the
laminate. Means at $v(\lambda)$ are affine in $\lambda$, and by \eqref{eq:bil} the identities
\eqref{eq:mart} hold at every point. So $e_2(F_w)$, $F_w^TJ_w$ and $W_w^2-p_wW_w$ are affine in
$\lambda$ along a fork. If $\lambda_-\le\theta\le\lambda_+$ and $\lambda_-<\lambda_+$, then
\begin{equation}\label{eq:cut}
   \avv\cdot v=\frac{\theta-\lambda_-}{\lambda_+-\lambda_-}\,\avv\cdot{v(\lambda_+)}
              +\frac{\lambda_+-\theta}{\lambda_+-\lambda_-}\,\avv\cdot{v(\lambda_-)} .
\end{equation}
A \emph{stopping rule} is a condition on points which is closed along each fork and fails at the
root. Given one, visit the root. At a visited fork $v$ let $\lambda_+$ be the least
$\lambda\in[\theta,1]$ at which $v(\lambda)$ satisfies the rule, or $1$ if there is none, and let
$\lambda_-$ be the largest such $\lambda\in[0,\theta]$, or $0$. Replace the children of $v$ by
$v(\lambda_+)$ and $v(\lambda_-)$, with the proportions of \eqref{eq:cut}. A new child that
satisfies the rule is a \emph{stop} and is not developed. A new child that does not is $v_1$ or
$v_2$ itself. It is visited in turn, and developed if it is a fork. The result is a finite tree of
visited points, the \emph{stopped laminate} (Figure~\ref{fig:cut}). Its terminal points are the stops and the leaves
reached without stopping. Each visited point $w$ has a weight $\pi(w)$, the product of the new
proportions along its path. By \eqref{eq:cut} the weighted mean over the two new children of a
visited fork is the mean at the fork, for the laws on leaves and for the three expressions in
\eqref{eq:mart}. In particular
\begin{equation}\label{eq:stoplaw}
     \sum_{\tau\ \mathrm{terminal}}\pi(\tau)\,\avv{\cdot}{\tau}=\av{\cdot}\,,
\end{equation}
and for visited points $w$ of which none lies below another,
$\sum_w\pi(w)\avv{\phi}{w}\le\av\phi$ for every function $\phi\ge0$ on the leaves. A \emph{path}
is a terminal point together with the visited points above it. For a property of visited points, the
\emph{first} points with the property are those with no point above them having it. None of them lies
below another, and every path through a point with the property passes through a first one.

\subsection{Large fields}\label{sec:large}
Let $|\cof E|$ be the Frobenius norm of the matrix of cofactors of $E=E_{1/b}$.

The next lemma carries the weight of Theorem~\ref{thm:laminates}. Its idea is this. At a point $w$
of the laminate where the conducting phase has proportion at least $\frac12$, the mean field $E_w$ is
a positive semidefinite matrix, which may be as large as $(1-p_w)/b$, plus a remainder bounded by
the mean of a function whose mean square is bounded (see \eqref{eq:PH} below). A positive
semidefinite matrix with two large eigenvalues has a large positive $e_2$. So where the mean field
is large in two directions its signed area $e_2(E_w)$ is large and positive, unless the remainder
is large too, which is rare. But $e_2(E_w)$ is the mean of $e_2(E)$ over the leaves below $w$, and
over the whole laminate this mean is $e_2(I)=3$. Stopping the laminate where the energy first
reaches a high level turns this into a bound on the weight of the leaves with large minors.

\begin{lemma}[No concentration of area]\label{lem:conc}
For every $\eps_0>0$ there are $R<\infty$ and $b_0>0$ such that every laminate with $f=1-b$,
$0<b<b_0$, and $\Bs_t\le1$ satisfies
\[
     \avx{|\cof E|\,\one_{\{|E|^2\ge R\}}}\ \le\ \eps_0 .
\]
\end{lemma}
\begin{proof}
Suppose not. Then for some $\eps_0>0$ there are laminates $\Ls_k$ with $b_k\to0$, $\Bs_t\le1$ and
numbers $R_k\to\infty$ such that $\avx{|\cof E|\one_{\{|E|^2\ge R_k\}}}>\eps_0$ for every $k$. We
may assume $b_k\le\frac12$. We fix $k$ in the notation and write $b=b_k$. All bounds below are
uniform in $k$.

\step{Notation.} Let $J=(b+\chi)E/(1+b)$, the current at contrast $1+1/b$ divided by $1+1/b$. Its
columns are solenoidal. On the leaves let $\Lambda=E^TJ$ and $q=1+\tr\Lambda$, and for a point $w$
let
\[
   \Lambda_w=E_w^TJ_w,\qquad q_w=1+\tr\Lambda_w,\qquad m_w=\frac{e_2(E_w)}{q_w}.
\]
By \eqref{eq:mart}, $\Lambda_w=\avv\Lambda w$, a positive semidefinite matrix, $q_w=\avv qw\ge1$ and
$e_2(E_w)=\avv{e_2(E)}w$. At the root $\Lambda=K(\sigma)/\sigma$ with $\sigma=1+1/b$, and
$K(\sigma)\le\sigma I$ by Lemma~\ref{lem:field} with the trial field $e=v$. So $1\le q_{\rm root}\le4$
and $m_{\rm root}=3/q_{\rm root}\in(0,3]$.

Let $\alpha=1/(1+t)$. By Lemma~\ref{lem:Y}(i), $E=\alpha(I+Y)=F_0-\alpha W/b$ with $F_0=I+\alpha D$.
Let $V=\chi W/b$ and
\[
     Z=|F_0|+2\alpha|V|+|J| .
\]
Then $\av{Z^2}\le C_Z$ with $C_Z$ depending on $t$ only. Indeed $\av{|D|^2}\le\Bs\le1$ by
Lemma~\ref{lem:Y}(ii), $\av{|J|^2}\le\av{\tr\Lambda}\le3$ because $|J|^2\le\tr(E^TJ)$ on every leaf,
and $W/b=tI-Y+D$ in the phase $\sigma$, where $\avx{|Y|^2}\le3ta+2$ by Lemma~\ref{lem:Y}(iii).

\step{A positive part.} For a point $w$ let $\Sigma_w=\avv{(W-W_w)^2}w$, a positive semidefinite matrix. By
\eqref{eq:mart} and \eqref{eq:trace},
\[
   \Sigma_w=\avv{\chi W}w-p_wW_w,\qquad \tr \Sigma_w=p_w(1-p_w).
\]
Hence $W_w=(bV_w-\Sigma_w)/p_w$, and at every point with $p_w\ge\frac12$
\begin{equation}\label{eq:PH}
  E_w=P_w+\Xi_w,\qquad P_w=\frac{\alpha\,\Sigma_w}{b\,p_w}\succeq0,\quad |P_w|\le\frac{1-p_w}{b},\qquad
  \Xi_w=F_{0,w}-\frac{\alpha V_w}{p_w},\quad |\Xi_w|\le\avv Zw .
\end{equation}
Also $|J_w|\le\avv Zw$.

\step{The weighted law.} Give each leaf its weight times $q/q_{\rm root}$. This is a probability law
$\PP^*$ on the leaves. For a stopped laminate we use the same symbol for the law on the pairs
$(\tau,\omega)$ of a terminal point $\tau$ and a leaf $\omega$ below it, in which the pair has
probability $\pi(\tau)$ times the weight of $\omega$ under $\avv\cdot\tau$ times
$q(\omega)/q_{\rm root}$. By \eqref{eq:stoplaw} its marginal on the leaves is the law just defined.
A pair \emph{passes through} a visited point $w$ if $w$ lies on the path of $\tau$, and it
\emph{ends in} a set $\mathcal A$ of leaves if $\omega\in\mathcal A$. By \eqref{eq:cut}, used at every
visited fork below $w$, the pairs that pass through $w$ and end in $\mathcal A$ have
$\PP^*$-probability $\pi(w)\avv{q\one_{\mathcal A}}w/q_{\rm root}$. In particular the pairs that pass
through $w$ have probability $\pi(w)q_w/q_{\rm root}$.

\step{The target.} Let $\ell_1\ge\ell_2\ge\ell_3$ denote the eigenvalues of a symmetric matrix. In the
phase $\sigma$ we have $\Lambda=E^TE$ and $q=1+|E|^2$. The singular values of $\cof E$ are the
products of pairs of singular values of $E$, so
$|\cof E|^2\le3\,\ell_1(\Lambda)\ell_2(\Lambda)\le3q^2\ell_2(\Lambda/q)$. Since $f\ge\frac12$ and
$q_{\rm root}\le4$, for every $\delta_0>0$
\[
  \eps_0<\frac{\sqrt3}{f}\av{\chi\,q\,\ell_2(\Lambda/q)^{1/2}\one_{\{q\ge R_k\}}}
        \le 8\sqrt3\,\bigl(\delta_0^{1/2}+\PP^*(\mathcal A)\bigr),\qquad
  \mathcal A=\{q\ge R_k,\ \ell_2(\Lambda/q)\ge\delta_0\}.
\]
Fix $\delta_0=\bigl(\eps_0/(16\sqrt3)\bigr)^2$ and $\eps_\star=\eps_0/(16\sqrt3)$. Then $\PP^*(\mathcal A)\ge\eps_\star$ for every $k$.

\step{Step 1. Rank.} Let $\nu=\min(\delta_0\eps_\star/32,\frac12)$. In any stopped laminate, the pairs
that end in $\mathcal A$ and pass through a visited point $w$ with $\ell_2(\Lambda_w/q_w)\le\nu$
have $\PP^*$-probability at most $2\nu/\delta_0\le\eps_\star/16$. To see this take the first such
points. At one of them let $u$ be a unit eigenvector of $\Lambda_w$ for $\ell_1$ and $\Pi=I-u\otimes u$.
Then $\avv{\tr(\Pi\Lambda\Pi)}w=\ell_2(\Lambda_w)+\ell_3(\Lambda_w)\le2\nu\,q_w$, while on
$\mathcal A$ we have $\tr(\Pi\Lambda\Pi)\ge\ell_2(\Lambda)+\ell_3(\Lambda)\ge\delta_0q$. So
$\delta_0\avv{q\one_{\mathcal A}}w\le2\nu\,q_w$. Multiply by $\pi(w)/q_{\rm root}$ and sum.

\step{Step 2. Two large directions have positive area.} Let $0<\eta\le\nu/4$. If a point $w$ has
\[
   p_w\ge\tfrac12,\qquad \ell_2(\Lambda_w/q_w)>\nu,\qquad \avv Zw\le\eta\,q_w^{1/2},
\]
then $m_w\ge\nu^2/(4\eta^2)$. Indeed the second singular value of $\Lambda_w=E_w^TJ_w$ is at most
that of $E_w$ times $|J_w|\le\eta q_w^{1/2}$, so the second singular value of $E_w/q_w^{1/2}$ exceeds
$\nu/\eta$. By \eqref{eq:PH}, $E_w/q_w^{1/2}=P+\Xi$ with $P\succeq0$ and $|\Xi|\le\eta$. So the two
largest eigenvalues $p_1\ge p_2$ of $P$ satisfy $p_2\ge\nu/\eta-\eta$. Expanding the quadratic
form $e_2$ and using \eqref{eq:e2},
\[
  m_w=e_2(P+\Xi)=e_2(P)+\bigl((\tr P)I-P\bigr):\Xi^T+e_2(\Xi)\ \ge\ p_1p_2-2\sqrt3\,p_1\eta-\eta^2 ,
\]
because the eigenvalues of $(\tr P)I-P$ lie in $[0,2p_1]$. Since $p_2\ge\nu/\eta-\eta>2\sqrt3\,\eta$,
the right side increases with $p_1$, so it is at least its value at $p_1=p_2$, hence at least
$(\nu/\eta-\eta)(\nu/\eta-5\eta)-\eta^2\ge\nu^2/\eta^2-6\nu\ge\nu^2/(4\eta^2)$,
since $\eta^2\le\nu/8$.

\step{Step 3. Points with a large mean of $Z$.} For $\eta>0$ and an integer $i\ge0$ let
\[
    a_i(\eta)=\frac4\eta\,2^{i/2}\av{Z\,\one_{\{Z\ge\eta2^{i/2}/2\}}} .
\]
In any stopped laminate, the pairs through a visited point $w$ with $2^i\le q_w\le2^{i+1}$ and
$\avv Zw\ge\eta\,q_w^{1/2}$ have $\PP^*$-probability at most $a_i(\eta)$. Indeed at a first such point
at least half of $\avv Zw\ge\eta2^{i/2}$ comes from the leaves with $Z\ge\eta2^{i/2}/2$, so
$\pi(w)\le2\eta^{-1}2^{-i/2}\pi(w)\avv{Z\one_{\{Z\ge\eta2^{i/2}/2\}}}w$, and the pairs through $w$ have
probability $\pi(w)q_w/q_{\rm root}\le2^{i+1}\pi(w)$. Sum over the first points. Summing the geometric
series at each value of $Z$,
\[
    \sum_{i\ge0}a_i(\eta)\ \le\ \frac{28}{\eta^2}\av{Z^2}\ \le\ \frac{28\,C_Z}{\eta^2}.
\]

\step{Step 4. Choice of the levels.} Let $\eta_0=\nu/4$. Passing to a subsequence of the
laminates we may assume that $a_i(\eta)$ converges as $k\to\infty$, to a limit $\bar a_i(\eta)$, for
every $i$ and every $\eta$ in the countable set $\{\eta_0/n:\ n\ge1\}$. By Fatou's lemma
$\sum_i\bar a_i(\eta)\le28C_Z/\eta^2$. Choose in turn
\begin{itemize}\itemsep0pt
\item an integer $m\ge3$ with $\sum_{i\ge m}\bar a_i(\eta_0)<\eps_\star/16$, and put $q_0=2^m$,
\item $c_1\ge1$ with $q_0(1/c_1+C_Z/c_1^2)<\eps_\star/8$, and $c_2=4c_1^2$,
\item $\eta\in\{\eta_0/n\}$ with $(c_2+4)/(c_2+1+\nu^2/(4\eta^2))<\eps_\star/4$,
\item an integer $j>m$ with $\bar a_j(\eta)<\eps_\star/16$, and put $q_\star=2^j$.
\end{itemize}
These numbers do not depend on $k$. For all large $k$ we have $R_k>q_\star$, $2q_\star b<\eps_\star/8$,
$\sum_{i=m}^{j}a_i(\eta_0)<\eps_\star/8$ and $a_j(\eta)<\eps_\star/8$. Fix such a $k$.

\step{Step 5. Stopping.} Stop the laminate $\Ls_k$ by the rule
\[
     q_w\ge q_\star\quad\text{or}\quad m_w\le-c_2-1 .
\]
It fails at the root, where $q_{\rm root}\le4<q_\star$ and $m_{\rm root}>0$. Since $q_w$ and
$e_2(E_w)$ are affine along each fork, the rule is closed along each fork. By continuity every visited point has $q_w\le q_\star$ and $m_w\ge-c_2-1$, a stop
has equality in one of the two, and a leaf reached without stopping has $q<q_\star$. Remove the
pairs that pass through a visited point $w$ of one of the following kinds.
\begin{enumerate}\itemsep0pt
\item[\textup{(1)}] $\ell_2(\Lambda_w/q_w)\le\nu$. By Step~1 this removes at most $\eps_\star/16$ of
the pairs ending in $\mathcal A$.
\item[\textup{(2)}] $p_w\le\frac12$. At the first such points $\pi(w)\le2\pi(w)(1-p_w)$, and
$q_w\le q_\star$. So these pairs have probability at most $2q_\star\av{1-\chi}=2q_\star b<\eps_\star/8$.
\item[\textup{(3)}] $q_w\le q_0$, and $(1-p_w)/b\ge c_1$ or $\avv Zw\ge c_1$. As in (2), and by
$\avv Zw^2\le\avv{Z^2}w$, these pairs have probability at most $q_0(1/c_1+C_Z/c_1^2)<\eps_\star/8$.
\item[\textup{(4)}] $q_0<q_w\le q_\star$ and $\avv Zw\ge\eta_0q_w^{1/2}$. By Step~3 the probability
is at most $\sum_{i=m}^{j}a_i(\eta_0)<\eps_\star/8$.
\item[\textup{(5)}] $q_w=q_\star$ and $\avv Zw\ge\eta\,q_\star^{1/2}$. By Step~3 the probability is
at most $a_j(\eta)<\eps_\star/8$.
\end{enumerate}
The remaining pairs that end in $\mathcal A$ have $\PP^*$-probability at least $\eps_\star-9\eps_\star/16>\eps_\star/4$. Let $w$
be a visited point on the path of one of them. If $q_w\le q_0$ then by (2), (3) and \eqref{eq:PH},
$|E_w|<2c_1$, so $m_w\ge-|E_w|^2\ge-c_2$ by \eqref{eq:e2}. If $q_w>q_0$ then by (1), (2), (4) and
Step~2 with $\eta_0$, $m_w>0$. So $m_w>-c_2-1$ at every visited point of its path, and its
terminal point is not a stop with $m_w=-c_2-1$. Nor is it a leaf reached without stopping, because a
leaf in $\mathcal A$ has $q\ge R_k>q_\star$. So it is a stop $\tau$ with $q_\tau=q_\star$, and by
(1), (2), (5) and Step~2 with $\eta$, $m_\tau\ge\nu^2/(4\eta^2)$.

On the other hand $m_\tau+c_2+1\ge0$ at every terminal point, and by \eqref{eq:mart} and
\eqref{eq:stoplaw}
\[
  \sum_\tau\frac{\pi(\tau)q_\tau}{q_{\rm root}}\,m_\tau
    =\frac1{q_{\rm root}}\sum_\tau\pi(\tau)\avv{e_2(E)}\tau=\frac{e_2(I)}{q_{\rm root}}=m_{\rm root}\le3 .
\]
By Markov's inequality the terminal points with $m_\tau\ge\nu^2/(4\eta^2)$ carry
$\PP^*$-probability at most $(c_2+4)/(c_2+1+\nu^2/(4\eta^2))<\eps_\star/4$. This contradicts the
bound from below.
\end{proof}

\subsection{Proof of Theorem \texorpdfstring{\ref{thm:laminates}}{2}}
Let $0<\delta<1$. We find $b_0$ such that $\Bs\ge L-3\delta$ for every laminate with $0<b<b_0$, which
proves the theorem since $\delta$ is arbitrary. We may assume $\Bs\le1$, since $L<1$. By the definition of $e_2$,
$e_2(Y)=(1+t)^2e_2(E)-2(1+t)\tr E+3$, so $e_2(Y)^-\le4|\cof E|+6|E|$, because $|e_2(E)|\le\sqrt3\,|\cof E|$, $|\tr E|\le\sqrt3\,|E|$ and $1+t\le\frac32$. Choose $\Delta=\delta/24$, then
$\kappa$ with $C_\Delta\kappa\le\delta/4$. Let $R$ and $b_0$ be given by Lemma~\ref{lem:conc} for
$\eps_0=\delta/32$. Its conclusion persists when $R$ is increased, so we may take
$R\ge(288/\delta)^2$. Decrease $b_0$ so that $b_0\le\min(\kappa,\frac12,\delta^2/9)$ and
$\kappa/b_0\ge2+2R^{1/2}$. Let $0<b<b_0$. Since $|Y|\le(1+t)|E|+\sqrt3$, where $|Y|>\kappa/b$ we have
$|E|\ge(|Y|-\sqrt3)/(1+t)\ge R^{1/2}$, hence
\[
  \avx{e_2(Y)^-\one_{\{|Y|>\kappa/b\}}}\le4\eps_0+6R^{-1/2}\avx{|E|^2}\le\frac\delta8+\frac{36}{R^{1/2}}
      \le\frac\delta4 ,
\]
where $\avx{|E|^2}\le\av{\tr\Lambda}/f\le6$. Lemma~\ref{lem:moderate} and
$\avx{|Y|^2}\le3ta+2\le5$ bound the mean over $\{|Y|\le\kappa/b\}$ by $\delta/4+6\Delta=\delta/2$. So
$\avx{e_2(Y)^-}\le\delta$, and Proposition~\ref{prop:area} gives
$\Bs\ge L-2\delta-3b^{1/2}\ge L-3\delta$. \qed

\section{A cell below \texorpdfstring{$L$}{L}}\label{sec:cell}
\subsection{Selections and the two conductivities}\label{sec:select}
A \emph{local laminate} is a finite binary tree with unit normals and proportions at its forks, as in
Section~\ref{sec:fields}, whose leaves, called \emph{states}, carry symmetric matrices $U_\alpha$
instead of phases.

The cell is built from a matrix field $G$, its macroscopic field to leading order, and matrices
$U_\alpha$, its currents to leading order on the layers of a local laminate. What is asked of them
is the following.

\textbf{Selection data} consist of a periodic function $\psi\in W^{2,\infty}(\Tt)$ and, for almost
every $y\in\Tt$, a local laminate with at most $N_0$ forks, depending measurably and boundedly on
$y$, such that, with $G=I+D^2\psi$ and almost everywhere,
\begin{enumerate}\itemsep0pt
\item[\textup{(S1)}] $P_\alpha:=G-U_\alpha\succeq0$ and $P_\alpha U_\alpha=0$ for every state $\alpha$,
\item[\textup{(S2)}] at every fork of the local laminate the means of $U$ over the two children
differ by a matrix that annihilates the normal of the fork,
\item[\textup{(S3)}] the mean $U(y)$ of the $U_\alpha$ over the states satisfies $\dv U=0$ on $\Tt$
and $\int_{\Tt}U=\frac Q3I$ with $0<Q<1$.
\end{enumerate}
Condition (S1) says that in a common eigenframe $U_\alpha$ keeps some of the eigenvalues of $G$ and
$P_\alpha$ the others, and that every negative eigenvalue of $G$ is kept by $U_\alpha$. We write $\avs{\cdot}$ for the mean over $y$ and the states, and put
\begin{equation}\label{eq:beta}
   t=\frac1{3-Q}\in(\tfrac13,\tfrac12),\qquad \Hs=\avs{e_2(U_\alpha)},\qquad \beta=L(t)+2t^2\Hs .
\end{equation}

\textbf{The material.} Let $b>0$ be small. In the state $\alpha$ at the point $y$ start with the
pure phase $\sigma$ and layer it three times with the phase $1$, normal in turn to the three
eigenvectors of $P_\alpha$, removing at the $i$-th step the fraction $bt\,p_i$ of the whole volume, where $p_i$ is the eigenvalue of $P_\alpha$ for the $i$-th eigenvector. For $\sigma\ne1$ and a
laminate with tensor $K$ and fraction $f_0$ of the phase $\sigma$ let
$\mathcal S=hf_0(K-I)^{-1}$, so that $\mathcal S=I$ for the pure phase. By the lamination formula,
layering with the phase $1$ in proportion $\theta$ normal to $n$ changes $f_0$ to $(1-\theta)f_0$
and $\mathcal S$ to $\mathcal S+hf_0\theta\,n\otimes n$. So we take $\theta=bt\,p_i/f_0$ at the $i$-th step, and the three layers, a layer of proportion zero being omitted, give a laminate of the
two phases with
\begin{equation}\label{eq:Kalpha}
   f_\alpha=1-bt\,\tr P_\alpha,\qquad K_\alpha(\sigma)=I+hf_\alpha\,(I+hbt\,P_\alpha)^{-1}.
\end{equation}
This is Tartar's formula for coated laminates \cite{tartar}, \cite[Section~9.4]{book}, with core
$\sigma$ and coating $1$. Joining these by the local laminate at $y$ gives a laminate $\Ls_b(y)$ of the two phases, of rank at
most $N_0+3$, with a tensor $K_y(\sigma)$. Finally let $K_b(\sigma)$ be the effective tensor of the
periodic coefficient $y\mapsto K_y(\sigma)$ on $\Tt$. The mean of $\tr D^2\psi$ is zero, so
$\avs{\tr P_\alpha}=3-Q=1/t$ and the mean volume fraction of the phase $\sigma$ is $\avs{f_\alpha}=1-b$.

\begin{proposition}\label{prop:limit}
Given selection data there are $C$ and $b_1>0$ such that for $0<b\le b_1$ the following holds. Let
$s_1,s_2$ be numbers with
\[
     \frac3{\tr\bigl(K_b(\sigma_c)^{-1}\bigr)}\ \le\ s_c\ \le\ \frac{\tr K_b(\sigma_c)}3,\qquad \sigma_c=1+\frac cb,\quad c=1,2 .
\]
Then the quantity $\Bs_t$ formed by \eqref{eq:score} from $s_1,s_2$ in place of the two
conductivities satisfies $|\Bs_t-\beta|\le Cb$.
\end{proposition}
\begin{proof}
\step{Step 1. One space for both scales.} Let $\Omega$ be the set of pairs $(y,\alpha)$ with the
probability measure $dy$ times the weights of the states at $y$. Let $\Gs_{\rm loc}$ consist of the
fields $g(y,\alpha)$ in $L^2(\Omega;\R^3)$ which for almost every $y$ are gradients of the local
laminate at $y$, and $\Gs_{\rm per}$ of the fields $\nabla u(y)$ with $u\in H^1(\Tt)$. They are
orthogonal, because a local gradient has mean zero over the states. Let
$\Gs=\Gs_{\rm loc}\oplus\Gs_{\rm per}$ with projection $\Gamma$. By the lemma of Lax and Milgram,
Lemma~\ref{lem:field} holds with $1+h\chi$ replaced by a bounded measurable field $A$ of symmetric
matrices with $A\succeq c_AI$, $c_A>0$: the effective tensor $\av{AE}$ satisfies
$v\cdot\av{AE}v=\min\{\av{e\cdot Ae}:\ e-v\in\Gs\}$. Take $A=K_\alpha(\sigma)$, $\sigma>0$.
Write a competitor as $e=v+\nabla u+g$ with $g\in\Gs_{\rm loc}$. For fixed $u$ the minimum over $g$
is taken at each $y$ separately, in the finite-dimensional space of gradients of the local laminate
at $y$, and its minimiser depends measurably on $y$. It equals
$(v+\nabla u)\cdot K_y(\sigma)(v+\nabla u)$ by Lemma~\ref{lem:fork} at each fork of the local
laminate. The proof of that lemma uses of the leaves only that their tensors are symmetric and
positive definite. Minimising then over $u$ gives
$v\cdot K_b(\sigma)v$. So $K_b(\sigma)$ is the effective tensor of $(\Omega,\Gs,K_\alpha(\sigma))$.

\step{Step 2. The normalised current.} Fix $c\in\{1,2\}$, let $\sigma=1+c/b$ and write $P=P_\alpha$,
$U=U_\alpha$, $p=\tr P$. By \eqref{eq:Kalpha} with $hb=c$ the normalised resistivity is
\[
   Z_b:=\sigma K_\alpha(\sigma)^{-1}=(I+ctP)\Bigl(I+\frac{bc}{b+c}\,t\,(P-pI)\Bigr)^{-1}.
\]
Since $P$ is bounded, $Z_b$ is an analytic function of $b$ near $0$ with values in bounded
symmetric matrix fields, and
\[
    Z_0=I+ctP\succeq I,\qquad \dot Z:=\frac{dZ_b}{db}\Big|_{b=0}=t\,(I+ctP)(pI-P).
\]
Let $\Ks$ be the space of matrix fields with solenoidal columns, the kernel of $\Gamma$. If $E$ is
the field matrix of Step~1, then $J_b:=K_\alpha E/\sigma$ satisfies
\begin{equation}\label{eq:Jb}
     J_b\in\Ks,\qquad (1-\Gamma)(Z_bJ_b)=I,\qquad \avs{J_b}=N_b:=K_b(\sigma)/\sigma .
\end{equation}
The operator $(1-\Gamma)Z_b(1-\Gamma)$ on $\Ks$ is self-adjoint, analytic in $b$, and at least the
identity at $b=0$. So \eqref{eq:Jb} determines $J_b$, and $J_b=J_0+b\dot J+O(b^2)$ in $L^2$. We
claim that
\begin{equation}\label{eq:J0}
     J_0=\frac{I+ct\,U_\alpha}{1+ct} .
\end{equation}
Indeed $U_\alpha\in\Ks$: it is orthogonal to $\Gs_{\rm loc}$ by (S2) and to $\Gs_{\rm per}$ because
$\dv U=0$. By (S1), $(I+ctP)(I+ctU)=I+ctG$. And $(1-\Gamma)G=I$ because the columns of
$G-I=D^2\psi$ are in $\Gs_{\rm per}$. So $(1-\Gamma)(Z_0J_0)=(1+ct)I/(1+ct)=I$.

\step{Step 3. The first variation.} For $u,v\in\R^3$, \eqref{eq:Jb} gives
$\avs{J_bu\cdot Z_bJ_bv}=\avs{J_bu\cdot(1-\Gamma)(Z_bJ_bv)}=\avs{J_bu}\cdot v$, so
$N_b=\avs{J_b^TZ_bJ_b}$. Differentiate at $b=0$. By the same identity each of the two terms that
contain $\dot J$ equals $\dot N$, hence
\[
    \dot N=-\avs{J_0^T\dot ZJ_0},\qquad N_0=\avs{J_0}=\Bigl(1-\frac{c}{3(1+ct)}\Bigr)I .
\]
The matrices $P$ and $U$ commute and $PU=0$. Expanding,
$\tr[(I+ctU)(I+ctP)(pI-P)(I+ctU)]=2p+2ct\,(p\tr U+e_2(P))+c^2t^2p|U|^2$. Since $PU=0$ we have
$e_2(G)=e_2(P)+e_2(U)+p\tr U$, and $\avs{e_2(G)}=3$ because the mean of $\tr D^2\psi$ and the means
of the $2\times2$ minors of the Hessian $D^2\psi$ vanish. With $\avs p=1/t$ this gives
\begin{equation}\label{eq:Ndot}
  (1+ct)^2\tr\dot N=-2-2ct^2(3-\Hs)-c^2t^3\,\avs{p_\alpha|U_\alpha|^2}.
\end{equation}

\step{Step 4. The test.} Since $N_b=N_0+b\dot N+O(b^2)$ and $N_0$ is a multiple of $I$, both
$\tr N_b/3$ and $3/\tr(N_b^{-1})$ equal $n_0+b\tr\dot N/3+O(b^2)$, where $n_0=1-c/(3(1+ct))$. So does
$s_c/\sigma_c$. Now $M_c=b(s_c-1)/(c(1-b))=\bigl((1+b/c)\,s_c/\sigma_c-b/c\bigr)/(1-b)$, hence
\[
   M_c=n_0+b\Bigl(\frac{\tr\dot N}3+n_0+\frac{n_0-1}c\Bigr)+O(b^2)
      =1-\frac{c}{3(1+ct)}+b\,\frac{c\beta+c^2B_0}{3(1+ct)^2}+O(b^2),
\]
with $B_0=t^2\bigl(Q-t\avs{p_\alpha|U_\alpha|^2}\bigr)$. The second equality is \eqref{eq:Ndot},
$Q=3-1/t$ and $t(5-1/t-6t)=L(t)$. Inserting $c=1,2$ in \eqref{eq:score}, the terms of order one
cancel, $B_0$ cancels, and $\Bs_t=2(\beta+B_0)-(\beta+2B_0)+O(b)=\beta+O(b)$.
\end{proof}

\textbf{Laminates attain $L(t)$.} Let $0<Q<1$, $\psi=0$, so that $G=I$, and take at every point
the same four states $0$, $e_1\otimes e_1$, $e_2\otimes e_2$, $e_3\otimes e_3$ with weights $1-Q$,
$\frac Q3$, $\frac Q3$, $\frac Q3$, joined by a local laminate as in Rule~A of
Section~\ref{sec:selections}. These are selection data with $\Hs=0$. The material is then one
laminate of the two phases, of volume fraction $1-b$, and Proposition~\ref{prop:limit} gives
$\Bs_t=L(t)+O(b)$ for it, with $t=1/(3-Q)$ any number in $(\frac13,\frac12)$. So $L(t)$ cannot be
improved in Theorem~\ref{thm:laminates}.

For a cell below $L(t)$ we need selection data with $\Hs<0$. A state with $e_2(U_\alpha)<0$ keeps a
negative and a positive eigenvalue of $G$ (Figure~\ref{fig:square}), so $G$ must have a negative
eigenvalue there, and by (S1) every state at that point keeps it.

\subsection{The potential}\label{sec:potential}
We shall take $U=\kappa(\alpha_0I-\cof D^2\psi)$ with small $\kappa>0$, which is divergence free
with mean $\kappa\alpha_0I$ for every periodic $\psi$. In the eigenframe of $H=D^2\psi$ its entries
are $\kappa S_i$, in the notation below, and those of $G$ are $g_i$. A state keeps $g_i$ or not, so
$U$ is a mean of states only if each $\kappa S_i$ lies between $0$ and $g_i$. Where $g_1<0$ every
state keeps it, which forces the equation $g_1=\kappa S_1$ there. This is a fully nonlinear equation
for $\psi$ of second order. Lemma~\ref{lem:potential} solves it on a set of positive volume and keeps
the inequalities elsewhere. A partial Legendre transform is used because it turns the condition
that an eigenvalue of $G$ vanishes into the linear condition $w_{xx}=0$.

For a symmetric matrix $H$ with eigenvalues $\lambda_1\le\lambda_2\le\lambda_3$ and a number
$\alpha_0$ let
\[
   g_i=1+\lambda_i,\qquad S_1=\alpha_0-\lambda_2\lambda_3,\quad S_2=\alpha_0-\lambda_1\lambda_3,\quad
   S_3=\alpha_0-\lambda_1\lambda_2 .
\]
\begin{lemma}\label{lem:potential}
There are $\alpha_0\in(0,\frac49)$ and positive numbers $\kappa_0,c_0,C_0$, and for every
$0<\kappa\le\kappa_0$ a periodic $\psi\in W^{2,\infty}(\Tt)$, such that $H=D^2\psi$ satisfies almost
everywhere
\begin{enumerate}\itemsep0pt
\item[\textup{(i)}] $|H|\le C_0$ and $g_2,g_3,S_2,S_3\ge c_0$,
\item[\textup{(ii)}] $g_1=\kappa S_1$ where $S_1<0$, and the set $\{S_1\le-c_0\}$ has volume at least $c_0$,
\item[\textup{(iii)}] $g_1\ge\kappa S_1+c_0S_1^2$ where $S_1\ge0$.
\end{enumerate}
\end{lemma}
\begin{proof}
Step~1 changes variables so that the vanishing of $g_1$ becomes the equation $w_{xx}=0$. Steps~2
and~3 give a background potential for which $g_1=0$ on a slab and the product
$\lambda_2\lambda_3$ has a strict maximum $\frac49$ at one point of the slab. Step~4, the main step,
solves $g_1=\kappa S_1$ near that point, where $S_1$ changes sign once $\alpha_0$ is just below
$\frac49$. Steps~5 and~6 change the solution where $S_1>0$, so that $g_1>0$ there, and join it to the
background.

\step{Step 1. A partial Legendre transform.} Write $X=(x,q)$ with $x\in\R$, $q\in\R^2$. Let
$w\in W^{2,\infty}_{\rm loc}(\R^3)$ be such that $\tilde w=w+x^2/2-|q|^2/2$ is periodic with
periods $20$ in $x$ and $20/N$ in $q_1,q_2$, and such that $B:=w_{qq}\succeq cI$ almost everywhere, $c>0$.
Put
\[
   \psi(x,y)=-\min_{q\in\R^2}\Bigl(\tfrac12|q-y|^2+\tilde w(x,q)\Bigr),\qquad y\in\R^2 .
\]
The function under the minimum is $w(x,q)-y\cdot q$ plus terms independent of $q$. It is strongly
convex in $q$, so the minimum is attained at a single point $q=q(x,y)$, the solution of
$y=w_q(x,q)$. The map $(x,q)\mapsto(x,w_q(x,q))$ is a bi-Lipschitz bijection of $\R^3$ which
commutes with the period translations, and $\psi$ has the same periods as $\tilde w$. The map is the
partial Legendre transform in the variables $q$, in the higher-dimensional form of Rios, Sawyer and
Wheeden \cite{rsw}. With
$\Phi=\psi+(x^2+|y|^2)/2=\max_q(y\cdot q-w(x,q))$ we have $\Phi_x=-w_x$ and $\Phi_y=q$ at
$q=q(x,y)$, so $\psi\in W^{2,\infty}$. Differentiating once more, with $d:=w_{qx}$,
\begin{equation}\label{eq:legendre}
\begin{gathered}
  I+D^2\psi=\mathbb G(D^2w):=\begin{pmatrix}-w_{xx}+d^TB^{-1}d&-d^TB^{-1}\\-B^{-1}d&B^{-1}\end{pmatrix},\\
  (v,l)\cdot\mathbb G\,(v,l)=-w_{xx}v^2+(l-dv)\cdot B^{-1}(l-dv)\qquad(v\in\R,\ l\in\R^2),
\end{gathered}
\end{equation}
at almost every $(x,y)$, the right side being evaluated at $(x,q(x,y))$. The volume element is
$dx\,dy=\det B\,dx\,dq$. So it is enough to find such a $w$ for which the eigenvalues of
$H=\mathbb G(D^2w)-I$ satisfy (i) to (iii) as functions of $X$. Repeating the cell $N$ times in
$y_1,y_2$ and replacing $\psi(z)$ by $\psi(20z)/400$ then gives a potential on $\Tt$ with the same
Hessians. We note two consequences of \eqref{eq:legendre}. First $\det\mathbb G=-w_{xx}/\det B$
and $-w_{xx}\ge g_1$ when $g_1\ge0$. Secondly, the quadratic form of $\mathbb G$ at $(v,l)$ is
the maximum over $m\in\R^2$ of $2l\cdot m-(v,m)\cdot D^2w\,(v,m)$, attained at $m=B^{-1}(l-dv)$.
Hence if $D^2w$ is changed by $-\eps\,\mathcal D$ with $\mathcal D$ symmetric, then to first
order $\mathbb G$ changes by $\eps\,\Theta^T\mathcal D\,\Theta$ with $\Theta(v,l)=(v,B^{-1}(l-dv))$.

\step{Step 2. A slab on which one eigenvalue vanishes.} Let $M=\pi N/10$ for a positive integer $N$. Let $r\in W^{2,\infty}_{\rm loc}(\R)$
have $r=0$ on $[-1,1]$ and $r''=-\frac{10}9$ for $1<|x|<10$, with $r+x^2/2$ of period $20$. This
is possible because $1+r''$ is even with mean zero over a period. Let $\zeta$ be a smooth even
cut-off with $0\le\zeta\le1$, $\zeta=1$ on $[-1,1]$ and $\zeta=0$ for $2\le|x|\le10$, and let
\[
  w_0=r(x)+\tfrac12|q|^2+M^{-2}\bigl(a_1(x)\cos Mq_1+a_2(x)\cos Mq_2\bigr),\qquad
  a_{1,2}(x)=\bigl(\tfrac25\pm\tfrac x{25}\bigr)\zeta(x).
\]
Extend $a_1,a_2$ from $[-10,10]$ with period $20$. Then $0\le a_i\le\frac{12}{25}$, $B=\diag(1-a_i\cos Mq_i)$ lies between $\frac{13}{25}I$ and
$\frac{37}{25}I$, and $d=O(M^{-1})$. In the \emph{slab} $|x|<1$ we have $w_{0,xx}=0$. By
\eqref{eq:legendre}, $\mathbb G$ is there the quadratic form $(l-dv)\cdot B^{-1}(l-dv)$ of rank two.
So in the slab
\begin{equation}\label{eq:slab}
   \lambda_1=-1,\qquad \lambda_2,\lambda_3\ge-\tfrac{12}{37},\qquad
   \lambda_2\lambda_3=F_0:=\det\bigl(B^{-1/2}(I_2+d\otimes d)B^{-1/2}-I_2\bigr),
\end{equation}
because the non-zero eigenvalues of $\mathbb G$ are those of $B^{-1/2}(I_2+d\otimes d)B^{-1/2}\succeq
B^{-1}$. Outside the slab $w_{0,xx}=-\frac{10}9+O(M^{-2})$, and $H$ is within $O(M^{-1})$ of
\[
     \diag\bigl(\tfrac19,\ c_1,\ c_2\bigr),\qquad c_i=\frac{a_i\cos Mq_i}{1-a_i\cos Mq_i}\in\bigl[-\tfrac{12}{37},\tfrac{12}{13}\bigr].
\]

\step{Step 3. The largest product.} We claim that for $N$ large there is $\varpi>0$ such that
\begin{enumerate}\itemsep0pt
\item[\textup{(B1)}] in the slab $\lambda_1\lambda_2$ and $\lambda_1\lambda_3$ are at most $\frac{12}{37}<\frac49$,
\item[\textup{(B2)}] in the closed slab $F_0\le\frac49$, with equality only at $X=0$ modulo the periods,
where the Hessian of $F_0$ is negative definite,
\item[\textup{(B3)}] outside the slab $g_1\ge\varpi$ and all three products
$\lambda_i\lambda_j$ are at most $\frac49-\varpi$.
\end{enumerate}
(B1) is \eqref{eq:slab}. For (B3), the products of two diagonal entries of the matrix displayed above
are at most $\frac19\cdot\frac{12}{13}$, or $(\frac{12}{37})^2$ when $c_1,c_2<0$, or, when
$c_1,c_2\ge0$,
\begin{equation}\label{eq:profile}
   c_1c_2\le\frac{a_1a_2}{(1-a_1)(1-a_2)}\le\frac{(2/5)^2-(x/25)^2}{(3/5)^2-(x/25)^2},
\end{equation}
which for $|x|\ge1$ is at most its value $\frac{99}{224}<\frac49$ at $|x|=1$. The diagonal entries of
$\mathbb G$ are at least $\frac{25}{37}$ up to $O(M^{-1})$. For (B2) use the variables
$(x,\phi_1,\phi_2)$, $\phi_i=Mq_i$. Then $d=-M^{-1}(a_i'\sin\phi_i)$ tends to zero with its
derivatives as $N\to\infty$, so $F_0\to c_1c_2$ in $C^2$ on the closed slab. By \eqref{eq:profile}
and the bound $(\frac{12}{37})^2$, the limit $c_1c_2$ is at most $\frac49$ with equality only at
$x=0$, $\cos\phi_1=\cos\phi_2=1$. At that point its Hessian is diagonal with entries
$-\frac2{405},-\frac{20}{27},-\frac{20}{27}$. Since $d=0$ at $\phi=0$ and $d$ enters $F_0$
quadratically, $F_0$ has there the same value $\frac49$ and the same vanishing gradient. For $N$ large
its Hessian is negative definite on a fixed neighbourhood of the point, which makes the point the only
maximum there, and $F_0<\frac49$ on the rest of the closed slab. Fix such an $N$.

\step{Step 4. Matching on a ball.} At $X=0$ we have $d=0$, $B=\frac35I_2$ and
$\mathbb G(D^2w_0)=\diag(0,\frac53,\frac53)$. Near this matrix the simple eigenvalue $g_1$ of
$\mathbb G(R)$ is an analytic function of the symmetric matrix $R$, and so is
$F(R)=\lambda_2\lambda_3=e_2(H)-\lambda_1(\tr H-\lambda_1)$. We want
\begin{equation}\label{eq:match}
     g_1(D^2w)=\kappa\,\bigl(\alpha_0-F(D^2w)\bigr).
\end{equation}
At $D^2w_0(0)$ the eigenvector of $g_1$ is the $x$ axis, so by \eqref{eq:legendre} the derivative of
$g_1$ in $w_{xx}$ is $-1$. By the implicit function theorem \eqref{eq:match} is equivalent, near
$D^2w_0(0)$, $\kappa=0$ and $\alpha_0=\frac49$, to an equation
\[
   w_{xx}=\mathcal F(\kappa,\alpha_0,w_{xq},w_{qq})
\]
with $\mathcal F$ analytic. For $\kappa=0$ it reads $w_{xx}=0$, since $g_1=0$ exactly when
$\det\mathbb G=0$. Prescribe $w=w_0$ and $w_x=w_{0,x}$ on $x=0$. These data are analytic near
$q=0$, and $w_0$ is analytic near $X=0$, where $r=0$ and $\zeta=1$. By the theorem of Cauchy and Kowalevski for an equation solved for its highest derivative in $x$
\cite[Chapter~1, Section~D]{folland}, with $\kappa$ and $\alpha_0$ carried as additional variables
in which nothing is differentiated, there is a solution $w^c$, analytic in
$(X,\kappa,\alpha_0)$ for $|X|\le5s$, $|\kappa|\le\kappa_1$, $|\alpha_0-\frac49|\le\kappa_1$,
for some $s,\kappa_1>0$. For $\kappa=0$ it is $w_0$, by uniqueness. So $w^c\to w_0$ in $C^4$ on
$|X|\le5s$ as $\kappa\to0$, uniformly in $\alpha_0$. Let $\mathsf D_j$ be the ball $|X|<js$. Decreasing
$s$ and $\kappa_1$ we may assume that $\overline{\mathsf D_5}$ lies in the slab and in one period, and
by (B2) that on it, for $w^c$,
\begin{equation}\label{eq:Sdef}
  S:=\alpha_0-F(D^2w^c)\quad\text{satisfies}\quad D^2S\succeq\varsigma I,\qquad
  \lambda_1<0<\lambda_2\le\lambda_3,\qquad B\succeq\tfrac12I,
\end{equation}
for some $\varsigma>0$. Now fix $\alpha_0<\frac49$ with $\frac49-\alpha_0\le\kappa_1$, so close to $\frac49$ that, for $w_0$, the products
in (B1) and (B3) are below $\alpha_0-\varpi_1$ and $F_0\le\alpha_0-\varpi_1$ in the slab outside
$\mathsf D_{1/2}$ and its translates by the periods, for some $\varpi_1>0$. Then for small $\kappa$
\begin{equation}\label{eq:Ssign}
   S\ge\tfrac12\varpi_1\ \text{on}\ \overline{\mathsf D_5}\setminus\mathsf D_{1/2},\qquad
   S\le-\tfrac12(\tfrac49-\alpha_0)\ \text{on a fixed ball about}\ 0 .
\end{equation}

\step{Step 5. Equality only where $S\le0$.} On $\mathsf D_5$ let $w_{\rm loc}=w^c-\eps_2(S^+)^3$ with
$S^+=\max(S,0)$ and $\eps_2>0$. The function $(S^+)^3$ is of class $C^2$. Its Hessian $\mathcal D$
vanishes where $S\le0$, and where $S>0$
\[
   3\varsigma S^2I\ \preceq\ \mathcal D=6S\,\nabla S\otimes\nabla S+3S^2D^2S\ \preceq\ C_1S\,I .
\]
By the last remark of Step~1, along $D^2w^c-\eps\mathcal D$, $0\le\eps\le\eps_2$, the
matrix $\mathbb G$ increases at the rate $\Theta^T\mathcal D\,\Theta$, where $\Theta$ and
$\Theta^{-1}$ are bounded. So each eigenvalue of $\mathbb G$ increases, by at least
$c_2\eps_2S^2$ and at most $C_2\eps_2S$, and the product of the two positive eigenvalues
$\lambda_2,\lambda_3$ increases by at most $C_3\eps_2S$. Take $\eps_2\le1/(2C_3)$. Then, for
$w_{\rm loc}$ on $\mathsf D_5$,
\begin{equation}\label{eq:lift}
  g_1=\kappa S\ \text{and}\ S_1=S\quad\text{where }S\le0,\qquad
  \tfrac12S\le S_1\le S\ \text{and}\ g_1\ge\kappa S+c_2\eps_2S^2\quad\text{where }S>0 .
\end{equation}

\step{Step 6. The rest of the slab.} In this step $\mathsf D_j$ stands for the ball together with
its translates by the periods. Let $\beta_0\ge0$ be a smooth function of $q$ with the periods
$20/N$ that vanishes exactly on $|q|\le s$ modulo the periods, and $r_1$ a smooth even function of
$x$ with $r_1=0$ on $|x|\le s$ and $r_1''>0$ for $s<|x|\le2$. Let
$W_1=\zeta(x)\bigl(\tfrac12x^2\beta_0(q)+r_1(x)\bigr)$, and let $\eta_c$ be a smooth cut-off equal to
$1$ on $\mathsf D_3$ and to $0$ outside $\mathsf D_4$. Put
\[
     w=w_0-\eps_1W_1+\eta_c\,(w_{\rm loc}-w_0),
\]
where the difference $w-w_0$ is extended periodically. We choose $\eps_1$ small, then $\eps_2$ small, then $\kappa_0$ small.
In the slab $W_{1,xx}=\beta_0+r_1''\ge0$, with a positive lower bound outside $\mathsf D_2$, and
$W_1=0$ on $\mathsf D_1$. The function $w-w_0$ is $O(\eps_1+\eps_2+\kappa)$ in $W^{2,\infty}$.
So $B\succeq\frac12I$ everywhere, the bounds on $g_2,g_3,S_2,S_3$ in (i) hold, and outside
$\mathsf D_1$ all three products stay below $\alpha_0-\frac12\varpi_1$, so $S_1\ge\frac12\varpi_1$
there. We check that $g_1$ is bounded below outside $\mathsf D_1$. Since
$g_1g_2g_3=\det\mathbb G=-w_{xx}/\det B$ and $g_2,g_3,\det B$ are bounded, it is enough to bound
$-w_{xx}$ below in the slab. Outside
the slab this is (B3). In the slab outside $\mathsf D_4$, $-w_{xx}=\eps_1W_{1,xx}$ is bounded
below. On $\mathsf D_4\setminus\mathsf D_3$ this changes by $O(\eps_2+\kappa)$ only. On
$\mathsf D_3\setminus\mathsf D_1$, $-w_{xx}\ge-w_{{\rm loc},xx}\ge g_1(D^2w_{\rm loc})\ge
c_2\eps_2(\varpi_1/2)^2$ by \eqref{eq:lift} and \eqref{eq:Ssign}. So outside $\mathsf D_1$
we have $g_1\ge c_3>0$ and $0<S_1\le C$, which gives (iii) there once $\kappa_0C+c_0C^2\le c_3$. On
$\mathsf D_1$ we have $w=w_{\rm loc}$, and \eqref{eq:lift} gives (iii) where $S>0$, with
$c_0\le c_2\eps_2$, and (ii) and (iii) where $S\le0$. The set $\{S_1\le-c_0\}$ contains the ball
of \eqref{eq:Ssign}, whose image in the variables $(x,y)$ has volume bounded below.
\end{proof}

\subsection{The selections}\label{sec:selections}
\begin{lemma}\label{lem:select}
There are selection data with $\Hs<0$.
\end{lemma}
\begin{proof}
Take $\alpha_0$, $\kappa$ and $\psi$ from Lemma~\ref{lem:potential}, with $\kappa$ small, and let
$H=D^2\psi$, $G=I+H$ and
\[
      U=\kappa\,(\alpha_0I-\cof H).
\]
The entries of $\cof H$ are $2\times2$ minors of a Hessian. So the columns of $\cof H$ are
divergence free and its mean is zero, first for smooth $\psi$ and then in $W^{2,\infty}$ by
mollification. Hence $U$ is symmetric with $\dv U=0$ and $\int U=\kappa\alpha_0I$, which is (S3)
with $Q=3\kappa\alpha_0$. Choose an orthonormal eigenframe $e_1,e_2,e_3$ of $H$ measurably, for instance by
orthonormalising in order the projections of the coordinate vectors on the eigenspaces, which are Borel
functions of $H$. In it the matrices
$G$ and $U$ are diagonal with entries $g_i$ and $u_i=\kappa S_i$.

Let $\vartheta_i=u_i/g_i$ for $i=2,3$. By (i), $0<\vartheta_i\le C\kappa$. Let $\vartheta_1=1$ where
$S_1<0$, where $g_1=u_1<0$ by (ii). Where $S_1\ge0$ let $\vartheta_1=u_1/g_1$ if $g_1>0$ and
$\vartheta_1=0$ if $g_1=0$. By (iii), $0\le\vartheta_1\le1$ and $u_1=\vartheta_1g_1$ in every case.
The states are triples $\iota=(\iota_1,\iota_2,\iota_3)$ of zeros and ones, with
\[
    U_{\iota}=\sum_i\iota_i\,g_i\,e_i\otimes e_i,\qquad P_{\iota}=G-U_{\iota}=\sum_i(1-\iota_i)\,g_i\,e_i\otimes e_i .
\]
So $P_{\iota}U_{\iota}=0$, and $P_{\iota}\succeq0$ if $\iota_1=1$ wherever
$g_1<0$. We use two rules.

\emph{Rule A}, where $\vartheta_1+\vartheta_2+\vartheta_3\le1$. Then $g_1\ge0$. The states are
$(1,0,0)$, $(0,1,0)$, $(0,0,1)$ and $(0,0,0)$ with weights $\vartheta_1,\vartheta_2,\vartheta_3$ and
$1-\sum\vartheta_i$. Any two of these four matrices differ on at most two of the three axes. Such a
law is the law of a local laminate satisfying (S2): choose two states of positive weights
$\omega,\omega'$, and let the two children carry the weight $\omega+\omega'$ on the one or on the
other of the two states and agree with the parent on the remaining states, with proportions
$\omega/(\omega+\omega')$ and $\omega'/(\omega+\omega')$. The means of the children differ on at
most two axes, and the third axis is the normal. Each child has one state fewer. Repeat. Every state
has $e_2(U_{\iota})=0$.

\emph{Rule B}, where $\vartheta_1+\vartheta_2+\vartheta_3>1$. Let $\iota_1$ be $1$ with
probability $\vartheta_1$, independently of $(\iota_2,\iota_3)$, which takes the values
$(1,0)$, $(0,1)$, $(0,0)$ with probabilities $\vartheta_2$, $\vartheta_3$,
$1-\vartheta_2-\vartheta_3$. Values of probability zero are left out. Where $\vartheta_1<1$ the first
fork separates $\iota_1=1$ from $\iota_1=0$. The
means of its children differ by $g_1e_1\otimes e_1$, and its normal is $e_2$. The forks below it
separate the values of $(\iota_2,\iota_3)$. Their children differ on the axes $e_2,e_3$
only, and their normal is $e_1$. So (S2) holds. The value $\iota_1=0$ occurs only where
$\vartheta_1<1$, where $g_1\ge0$. The mean of $e_2(U_{\iota})$ over the states is
\[
   \vartheta_1g_1\,(\vartheta_2g_2+\vartheta_3g_3)=u_1(u_2+u_3)=\kappa^2S_1(S_2+S_3).
\]
In both rules (S1) holds and the mean of $U_{\iota}$ over the states is
$\sum\vartheta_ig_i\,e_i\otimes e_i=U$. The local laminates have at most seven forks and depend
measurably on $y$.

Where $S_1<0$ we have $\vartheta_1=1$ and Rule B applies. There the mean of $e_2$ is negative, and
at most $-2c_0^2\kappa^2$ on the set $\{S_1\le-c_0\}$ of volume at least $c_0$. Rule B also applies
where $S_1\ge0$ and $\sum\vartheta_i>1$. There $\vartheta_1>1-2C\kappa$, while by (iii)
$\vartheta_1\le\kappa/(\kappa+c_0S_1)$. So $S_1\le C'\kappa^2$ and the mean of $e_2$ is at most
$C''\kappa^4$. Altogether $\Hs\le-2c_0^3\kappa^2+C''\kappa^4<0$ for $\kappa$ small.
\end{proof}

\subsection{One periodic cell}\label{sec:real}
For a measurable field $A$ of symmetric matrices on $\Tt$ with $c_AI\preceq A\preceq c_A^{-1}I$, $c_A>0$, let
$A^{\rm eff}$ be its effective tensor. Then for $v\in\R^3$
\begin{equation}\label{eq:twoforms}
  v\cdot A^{\rm eff}v=\inf_{\phi}\int_{\Tt}(v+\nabla\phi)\cdot A\,(v+\nabla\phi)
     =\sup_{j}\int_{\Tt}\bigl(2v\cdot j-j\cdot A^{-1}j\bigr),
\end{equation}
over smooth periodic functions $\phi$ and smooth periodic solenoidal fields $j$. The first formula is
the minimum property of Lemma~\ref{lem:field}, which holds for $A$ by the lemma of Lax and Milgram as
in Step~1 of Proposition~\ref{prop:limit}, and density. For the second, $2e\cdot j-j\cdot A^{-1}j\le e\cdot Ae$
pointwise, with equality for $j=Ae$, and $\int e\cdot j=v\cdot\int j$ when $e-v$ is a gradient.
The constant trials give $c_AI\preceq A^{\rm eff}\preceq c_A^{-1}I$. For two such fields $A,A'$, the
first formula for $A$ with the minimiser of $A'$ gives
$v\cdot(A^{\rm eff}-A'^{\rm eff})v\le c_A^{-2}\|A-A'\|_\infty|v|^2$, so the effective tensor is
continuous in $L^\infty$.

\begin{lemma}\label{lem:hom}
\begin{enumerate}\itemsep0pt
\item[\textup{(a)}] If $A_k\to A$ almost everywhere, with the same bounds, then $A_k^{\rm eff}\to A^{\rm eff}$.
\item[\textup{(b)}] Let $\Tt$ be the union, up to a null set, of finitely many disjoint open sets
$O_i$ with null boundaries, and let $A_i$ be $\Z^3$-periodic fields with the same bounds. Let
$A^{(m)}(x)=A_i(mx)$ for $x\in O_i$. Then $(A^{(m)})^{\rm eff}\to\bar A^{\rm eff}$ as
$m\to\infty$, where $\bar A=A_i^{\rm eff}$ on $O_i$, a field with the same bounds.
\end{enumerate}
\end{lemma}
\begin{proof}
(a) For a fixed smooth trial in either formula of \eqref{eq:twoforms} the integral converges by
dominated convergence. Optimise over the trials afterwards.

(b) Fix $v$, a smooth $\phi$ and $\eps'>0$, and let $V=v+\nabla\phi$. For each $i$ choose
smooth $\Z^3$-periodic functions $\omega_i^1,\omega_i^2,\omega_i^3$ such that the matrix with entries
$a_i^{kl}=(e_k+\nabla\omega_i^k)\cdot A_i\,(e_l+\nabla\omega_i^l)$ has mean within $\eps'$ of
$A_i^{\rm eff}$. Choose smooth $\zeta_i$ with compact support in $O_i$, $0\le\zeta_i\le1$, equal to $1$ on $O_i$ except on a set of measure at most $\tau$. Use the trial function
\[
   \phi_m(x)=\phi(x)+\frac1m\sum_i\zeta_i(x)\sum_kV_k(x)\,\omega_i^k(mx) .
\]
Where $\zeta_i=1$ we have $v+\nabla\phi_m=\sum_kV_k(x)\,(e_k+\nabla\omega_i^k)(mx)+O(1/m)$, and the
energy density is $\sum_{k,l}V_kV_l\,a_i^{kl}(mx)+O(1/m)$. The bounded periodic functions
$a_i^{kl}(mx)$ converge weakly to their means. Elsewhere the density is bounded, for large $m$, by a
constant independent of $\tau$. Hence
$\limsup_m v\cdot(A^{(m)})^{\rm eff}v\le\int V\cdot\bar AV+C\eps'+C_{\eps'}\tau$. Let $\tau\to0$,
then $\eps'\to0$, then take the infimum over $\phi$. The opposite inequality is proved in the same
way from the second formula. For a smooth solenoidal $j$ the trial current is
\[
   j_m(x)=j(x)+\operatorname{curl}\Bigl(\frac1m\sum_i\zeta_i(x)\sum_kj_k(x)\,\mathbf a_i^k(mx)\Bigr),
\]
where the smooth periodic vector potentials $\mathbf a_i^k$ are such that $e_k+\operatorname{curl}\mathbf a_i^k$
approximates in $L^2$ the current $p_i^k$ of the cell problem of $A_i$ with mean current $e_k$. The
matrix with entries $\int p_i^k\cdot A_i^{-1}p_i^l$ is $(A_i^{\rm eff})^{-1}$. Such potentials exist because a periodic
solenoidal field with mean zero is an $L^2$ limit of curls of trigonometric polynomials.
\end{proof}

\begin{proposition}\label{prop:real}
Let $y\mapsto\Ls(y)$ be a measurable field of laminates of the two phases on $\Tt$, of bounded rank.
Let $K_y(\sigma)$ be the tensor of $\Ls(y)$, $K(\sigma)$ the effective tensor of the coefficient
$y\mapsto K_y(\sigma)$, and $\bar f$ the mean over $y$ of the volume fraction of the phase $\sigma$.
For every finite set $\Sigma\subset(0,\infty)$ and every $\eps>0$ there is a cubic cell $S$ with
$\bigl||S|-\bar f\bigr|<\eps$ and
\[
    \frac3{\tr\bigl(K(\sigma)^{-1}\bigr)}-\eps\ \le\ \sigma_S(\sigma)\ \le\ \frac{\tr K(\sigma)}3+\eps
       \qquad(\sigma\in\Sigma),
\]
where $K_S(\sigma)=\sigma_S(\sigma)I$.
\end{proposition}
Measurable means that the trees are subtrees of one finite tree, and that the leaf labels, the
normals and the proportions, which may degenerate to $0$ or $1$, are measurable in $y$.

The second step of the proof is a case of the local character of the $G$-closure: a field of tensors,
each a limit of effective tensors of two-phase cells, is itself a limit, in the sense of
homogenisation, of two-phase mixtures with the same local volume fractions. For one conductivity
problem in any dimension this is due to Dal Maso and Kohn (unpublished, with a proof in
\cite[Chapter~2]{allaire}), after Lurie and Cherkaev and, independently, Tartar for two isotropic
conductors in the plane \cite[Section~1]{bb}. Raitums \cite{raitums} extended it to nonlinear strongly
monotone operators, and
Babadjian and Barchiesi \cite{bb} proved a variational version for convex energies of vector-valued
maps. Their theorem applies to several contrasts at once, on taking one potential for each
$\sigma\in\Sigma$. We give a direct proof, which keeps the cell periodic and makes it cubic.
\begin{proof}
Call a pair $(K(\cdot),f)$ \emph{approximable} if for every $\eps$ there is a measurable
$A\subset\Tt$ with $\bigl||A|-f\bigr|<\eps$ and $|K_A(\sigma)-K(\sigma)|<\eps$ for $\sigma\in\Sigma$.

\step{Laminates are approximable.} By induction on the rank. A pure phase is the cell $\Tt$ or
$\emptyset$. Let the root have proportions $\theta,1-\theta$ and a normal $n=k/|k|$ with $k\in\Z^3$.
Let $O_1=\{x:\ k\cdot x\in(0,\theta)\bmod1\}$ and $O_2$ the complementary open slabs. The coefficient
equal to constant tensors $K_1$ on $O_1$ and $K_2$ on $O_2$ has as effective tensor the lamination
formula, the fields being constant on each $O_i$ as in Lemma~\ref{lem:fork}. If $A_1,A_2$ are cells
for the two subtrees, let $A^{(m)}=\{x\in O_i:\ mx\in A_i\}$. By Lemma~\ref{lem:hom}(b),
$K_{A^{(m)}}(\sigma)$ tends to the lamination formula of $K_{A_1}(\sigma)$ and $K_{A_2}(\sigma)$, and
$|A^{(m)}|\to\theta|A_1|+(1-\theta)|A_2|$. The lamination formula is continuous in the tensors and in
$n$, and the rational directions are dense.

\step{Fields of laminates.} If $\Ls(y)$ is constant on each cube of a partition of $\Tt$ into cubes
of side $1/k$, then Lemma~\ref{lem:hom}(b), with the cubes as the $O_i$ and the cells just found, and the
continuity of the effective tensor in $L^\infty$, show that $(K,\bar f)$ is approximable. In general let $\pi(y)$ collect the labels, normals and
proportions of $\Ls(y)$, a bounded measurable vector. In each cube $O$ of side $1/k$ choose a point
$y_O$ at which $|\pi(y_O)-\bar\pi_O|^2$ is at most twice the mean of $|\pi-\bar\pi_O|^2$ over $O$,
where $\bar\pi_O$ is the mean of $\pi$ over $O$. Let $\pi_k=\pi(y_O)$ on $O$. Then $\pi_k\to\pi$ in
$L^2$, because the means over the cubes do, and almost everywhere along a subsequence. The labels
are then eventually equal, the tensors of the sampled laminates converge to $K_y(\sigma)$ almost
everywhere, and so do the fractions. By Lemma~\ref{lem:hom}(a), $(K,\bar f)$ is approximable.

\step{Cubic symmetry.} Let $A$ be a cell for $(K,\bar f)$ and $\eps$. The set
$\Delta=\{0<x_3<x_2<x_1<\frac12\}$ and its images $g\Delta$ under the $48$ signed permutation matrices
$g$ are disjoint and fill $\Tt$ up to a null set. Let
\[
     S^{(m)}=\bigcup_g\,\{x\in g\Delta:\ m\,g^{-1}x\in A\}.
\]
It is cubic. On $g\Delta$ its coefficient is $A_g(mx)$, where
$A_g(y)=1+h\chi_A(g^{-1}y)$ is $\Z^3$-periodic with effective tensor $gK_A(\sigma)g^T$. By
Lemma~\ref{lem:hom}(b), $\sigma_{S^{(m)}}(\sigma)\to\bar s(\sigma)$, where $\bar s(\sigma)I$ is the
effective tensor of the coefficient equal to $gK_A(\sigma)g^T$ on $g\Delta$, a multiple of $I$ by
symmetry. The constant trials in \eqref{eq:twoforms} give
$3/\tr(K_A(\sigma)^{-1})\le\bar s(\sigma)\le\tr K_A(\sigma)/3$, since the mean of $gMg^T$ over
the $48$ matrices $g$ is $(\tr M/3)I$. Also $|S^{(m)}|\to|A|$. Given $\eps$, take $A$ so accurate that these two bounds for $\bar s(\sigma)$,
which are continuous in $K_A(\sigma)$, are within $\eps/2$ of those of the statement, and then $m$ so
large that $\sigma_{S^{(m)}}(\sigma)$ and $|S^{(m)}|$ are within $\eps/2$ of $\bar s(\sigma)$ and $|A|$.
\end{proof}

\subsection{Proof of Theorem \texorpdfstring{\ref{thm:cell}}{3}}
Take the selection data of Lemma~\ref{lem:select}, with $t$ and $\beta<L(t)$ given by
\eqref{eq:beta}, and let $\eta=(L(t)-\beta)/4$. Let $C,b_1$ be as in Proposition~\ref{prop:limit}
and fix $b\le b_1$ with $Cb\le\eta$. The laminates $\Ls_b(y)$ of Section~\ref{sec:select} form a
measurable field of rank at most $N_0+3$ with $\bar f=1-b$. Apply Proposition~\ref{prop:real} with
$\Sigma=\{1+1/b,\,1+2/b\}$ and $\eps\to0$. It gives cubic cells $S_\eps$ with
$b_\eps=1-|S_\eps|\to b$ whose conductivities at $1+c/b$ lie within $\eps$ of the interval of
Proposition~\ref{prop:limit}. By \eqref{eq:secant} a conductivity function has slope at most $1$ on
$[1,\infty)$, so the conductivities of $S_\eps$ at $1+c/b_\eps$ differ from those at $1+c/b$ by at
most $c\,|1/b_\eps-1/b|\to0$. The expression \eqref{eq:score} is continuous in $b$ and in the two
conductivities. Hence $\Bs_t(S_\eps)$, formed with $b_\eps$, satisfies
$\limsup_{\eps\to0}\Bs_t(S_\eps)\le\beta+Cb\le L(t)-3\eta$. For small $\eps$ the cell $S_\eps$
has $\Bs_t\le L(t)-\eta$, and $b_\eps\le2b$ is as small as we please. \qed

\section{Free volume fractions: proof of Theorem \texorpdfstring{\ref{thm:main}}{1}}\label{sec:free}
Let $t,\eta$ be as in Theorem~\ref{thm:cell} and let $b_0$ be given by Theorem~\ref{thm:laminates}
for this $t$ and $\delta=\eta/2$. Let $S$ be a cubic cell of Theorem~\ref{thm:cell} with
$b=1-|S|<\min(b_0,\frac12)$, so that
\begin{equation}\label{eq:gap}
    \Bs_t(S)\le L(t)-\eta\qquad\text{and}\qquad\Bs_t(\Ls')\ge L(t)-\tfrac12\eta
\end{equation}
for every laminate $\Ls'$ in which the phase $\sigma$ has volume fraction exactly $f=1-b$. Let
\[
   \sigma_1=1+\frac1b,\qquad\sigma_2=1+\frac2b,\qquad\sigma_0=1+\omega,\qquad
   \omega=\frac{\eta\,b^3}{1600},\qquad \eps=\frac{\eta\,\omega\,b^3}{3200} .
\]
Suppose that a laminate $\Ls$, in which the phase $\sigma$ has volume fraction $p$, satisfies
$|\sigma_\Ls(\sigma_i)-\sigma_*(\sigma_i)|<\eps$ for $i=0,1,2$.

\emph{The fraction.} By \eqref{eq:secant} at $h=\omega$, the numbers
$(\sigma_*(\sigma_0)-1)/\omega$ and $(\sigma_\Ls(\sigma_0)-1)/\omega$ lie in $[f/(1+\omega),f]$ and
$[p/(1+\omega),p]$. For a pure phase, $p=0$ or $1$, this holds too, since then $\sigma_\Ls(1+h)=1+ph$.
The two numbers differ by less than $\eps/\omega$. Hence $|p-f|\le\omega+2\eps/\omega=:\tau$.

\emph{A correcting layer.} If $p>f$ layer $\Ls$ with the phase $1$ in proportion
$\theta=(p-f)/p$. If $p<f$ layer it with the phase $\sigma$ in proportion $\theta=(f-p)/(1-p)$.
If $p=f$ take $\theta=0$ and keep $\Ls$. The direction of any added layer is arbitrary. The result is a laminate $\Ls'$ with fraction exactly $f$, and
$\theta\le\tau/b$. For $\sigma>1$ the tensor $K$ of $\Ls$ has eigenvalues in $[1,\sigma]$, and the
tensor $K'$ of $\Ls'$ lies between the harmonic and the arithmetic mean of $K$ and the added phase,
with weights $1-\theta$ and $\theta$. This gives
$\tr K'\le\tr K+3\theta(\sigma-1)$ and $\tr K'\ge\tr K-3\theta\sigma(\sigma-1)$, so
\[
   |\sigma_{\Ls'}(\sigma_c)-\sigma_\Ls(\sigma_c)|\le\theta\,\sigma_c(\sigma_c-1)\le\frac{6\tau}{b^3}\qquad(c=1,2).
\]

\emph{The contradiction.} By \eqref{eq:score}, $\Bs_t$ is affine in the two conductivities with
coefficients $6(1+t)^2/(1-b)$ and $-\frac34(1+2t)^2/(1-b)$, of total size at most $33$. Hence
\[
  \Bs_t(\Ls')\le\Bs_t(S)+33\Bigl(\eps+\frac{6\tau}{b^3}\Bigr)
    \le L(t)-\eta+33\,\eps+\frac{198\,\omega}{b^3}+\frac{396\,\eps}{\omega\,b^3}<L(t)-\frac\eta2 ,
\]
by the choice of $\omega$ and $\eps$. This contradicts \eqref{eq:gap}. So no laminate is within
$\eps$ of $\sigma_*$ at the three contrasts, which proves Theorem~\ref{thm:main}. \qed

The proof gives slightly more. The cell is separated by the affine inequality \eqref{eq:gap} from
the closed convex hull of the pairs of conductivities of all laminates of its volume fraction. The
third contrast is used only to compare volume fractions.

\section{The formal statement}\label{sec:lean}
The following statement has been proved in Lean \cite{lean}, version 4.36.0, with Mathlib
\cite{mathlib}, as the theorem \texttt{Milton.P4.answer}, with no axioms beyond the three standard
ones (\texttt{propext}, \texttt{Classical.choice}, \texttt{Quot.sound}). We print it with the definitions
on which it rests. The three blocks below lie in the namespaces \texttt{Milton.Transport},
\texttt{Milton.P6} and \texttt{Milton.P4}. The sources and the checks of this paper are in the repository
\begin{center}\url{https://github.com/philippbogdan/milton-composites}\end{center}
with the statement in \texttt{Milton/Targets/P4.lean} and \texttt{Milton/Defs}, and the proof in
\texttt{Milton/P4}, ending with \texttt{Answer.lean}.

\emph{Laminates.} A tree, its validity, the compatible leaf fields and the energy of a tree:
{\footnotesize
\begin{verbatim}
abbrev X (d m : ℕ) := Fin m → Fin d → ℝ

inductive Tree (d : ℕ) where
  | leaf (b : Bool)
  | node (n : Fin d → ℝ) (θ : ℝ) (l r : Tree d)

variable {d m : ℕ}

def rankOne (n : Fin d → ℝ) (a : Fin m → ℝ) : X d m := fun j i => n i * a j

namespace Tree

def Valid : Tree d → Prop
  | leaf _ => True
  | node n θ l r => (∑ i, n i ^ 2) = 1 ∧ 0 < θ ∧ θ < 1 ∧ l.Valid ∧ r.Valid

def frac : Tree d → ℝ
  | leaf b => if b then 1 else 0
  | node _ θ l r => θ * l.frac + (1 - θ) * r.frac

def Leaf : Tree d → Type
  | leaf _ => Unit
  | node _ _ l r => Sum l.Leaf r.Leaf

def label : (t : Tree d) → t.Leaf → Bool
  | leaf b, _ => b
  | node _ _ l r, x => Sum.elim l.label r.label x

def avg : (t : Tree d) → (t.Leaf → ℝ) → ℝ
  | leaf _, u => u ()
  | node _ θ l r, u =>
      θ * l.avg (fun x => u (Sum.inl x)) + (1 - θ) * r.avg (fun x => u (Sum.inr x))

/-- Child means have the parent as barycentre. Each field jump is
parallel to the prescribed normal. -/
def Compatible : (t : Tree d) → X d m → (t.Leaf → X d m) → Prop
  | leaf _, F, u => u () = F
  | node n θ l r, F, u => ∃ a : Fin m → ℝ,
      l.Compatible (F + (1 - θ) • rankOne n a) (fun x => u (Sum.inl x)) ∧
      r.Compatible (F - θ • rankOne n a) (fun x => u (Sum.inr x))

end Tree

def treePower (t : Tree d) (L : Bool → X d m → ℝ) (F : X d m) : ℝ :=
  sInf {r | ∃ u : t.Leaf → X d m, t.Compatible F u ∧
    r = t.avg (fun x => L (t.label x) (u x))}
\end{verbatim}
}
\emph{The cell.} Gradients on the torus, the mean, and the cell problem:
{\footnotesize
\begin{verbatim}
abbrev T := UnitAddTorus (Fin 3)
abbrev H := Lp ℂ 2 (volume : Measure T)
abbrev W := PiLp 2 (fun _ : Fin 3 => H)

def load (e : Fin 3 → ℂ) : W :=
  WithLp.toLp 2 fun i => Lp.const 2 (volume : Measure T) (e i)

def mode (k : Fin 3 → ℤ) : H := UnitAddTorus.mFourierLp 2 k

def G : Submodule ℂ W :=
  (Submodule.span ℂ (Set.range (fun k : Fin 3 → ℤ =>
    (WithLp.toLp 2 fun i => (k i : ℂ) • mode k : W)))).topologicalClosure

def mean (J : W) (i : Fin 3) : ℂ := ∫ x : T, (J i) x

def Solves (s : Set T) (z : ℂ) (e : Fin 3 → ℂ) (E J : W) : Prop :=
  E - load e ∈ G ∧ J ∈ Gᗮ ∧
    ∀ i, ∀ᵐ x : T, (J i) x = (if x ∈ s then z else 1) * (E i) x
\end{verbatim}
}
\emph{The statement.}
{\footnotesize
\begin{verbatim}
abbrev Ratio := Set.Ioi (0 : ℝ)

def scalarPhase (z : ℝ) (b : Bool) (F : X 3 1) : ℝ :=
  (if b then z else 1) * ∑ i, (F 0 i) ^ 2

def basisLoad (i : Fin 3) : X 3 1 := fun _ => Pi.single i 1

/-- One third of the full trace. Competing trees can be anisotropic. -/
def reading (t : Transport.Tree 3) (z : Ratio) : ℝ :=
  (∑ i, treePower t (scalarPhase z.val) (basisLoad i)) / 3

/-- A single cubical period and the exact equilibrium problem on each load.
Only the mean current is required to be isotropic. -/
def specimen (S : Set P6.T) (s : Ratio → ℝ) : Prop :=
  MeasurableSet S ∧ 0 < volume.real S ∧ volume.real S < 1 ∧
  ∀ z : Ratio, ∀ e : Fin 3 → ℂ, ∃ E J,
    P6.Solves S (z.val : ℂ) e E J ∧ ∀ i, P6.mean J i = (s z : ℂ) * e i

/-- The product topology allows every finite list of real readings.
One valid tree must serve the list, with no restriction on its fraction. -/
def Answer : Prop :=
  ∃ S s, specimen S s ∧ s ∉ closure (reading '' {t | t.Valid})
\end{verbatim}
}
In words: there are a measurable set $S\subset\Tt$ with $0<|S|<1$ and a function $s$ on
$(0,\infty)$ such that for every $\sigma>0$ and every complex applied field $e$ the cell problem on $S$ has a
solution with mean current $s(\sigma)e$, and $s$ does not lie in the closure, for pointwise
convergence on $(0,\infty)$, of the functions $\sigma\mapsto\tr K_\Ls(\sigma)/3$ over all laminates
$\Ls$. A laminate is a finite binary tree with unit normals and proportions in $(0,1)$, and its
energy is the minimum of Lemma~\ref{lem:field} over the fields of Section~\ref{sec:fields}. This is
Theorem~\ref{thm:main} without the cubic symmetry of the cell and without the explicit contrasts.
Theorems~\ref{thm:laminates} and~\ref{thm:cell} in the form stated here are not part of the formal
statement. The formal proof has the same two parts, a bound on signed area uniform over all
laminates and a cell made from a periodic Hessian. It differs in two respects. It recovers the
volume fraction of a laminate from its conductivities at contrasts tending to $1$, and then tests
each laminate at $1+1/d$ and $1+2/d$ with $d$ the volume fraction of its phase of conductivity $1$, where Section~\ref{sec:free}
uses a correcting layer. And its estimate over laminates takes the conductivity at $1+d^4$ as a
further input, which Theorem~\ref{thm:laminates} does not need.

\smallskip
\textbf{Checks.} The single command \texttt{checks/run.sh} in the files that accompany this paper
recomputes the constants printed here and tests the identities, symbolically or in exact rational
arithmetic where that is possible and numerically on a stated number of cases otherwise. It does not
prove the estimates of Section~\ref{sec:lam}. The table \texttt{checks/TABLE.md}
lists each item with its check. A separate numerical search for laminates with small
$\Bs_t$, at $t=0.36$, $0.40$, $0.45$ (\texttt{checks/search}), found nothing against
Theorem~\ref{thm:laminates}. Six laminates that it found at $b=10^{-3}$ and $10^{-4}$, of $7$ to $67$
forks, are kept with exact rational data: their $\Bs_t$ lies below $L(t)$ by between $0.04\,b^{1/2}$ and
$0.12\,b^{1/2}$.

\smallskip
\textbf{Use of generative AI.} Generative AI tools were used to develop and check mathematical
arguments, write the Lean proof and the computational checks, and draft the manuscript.

\end{document}